\documentclass[11pt]{amsart}

\usepackage[T1]{fontenc}
\usepackage{lmodern}
\usepackage{amsmath,amssymb,mathtools}
\usepackage{enumitem}
\usepackage{microtype}

\usepackage[colorlinks=true,linkcolor=blue,citecolor=blue,urlcolor=blue]{hyperref}
\usepackage[margin=29mm,bottom=29mm]{geometry}

\newtheorem{theorem}{Theorem}[section]
\newtheorem{proposition}[theorem]{Proposition}
\newtheorem{lemma}[theorem]{Lemma}
\newtheorem{corollary}[theorem]{Corollary}

\newtheorem*{criterionintro}{Theorem A}
\newtheorem*{specializationintro}{Theorem B}
\theoremstyle{definition}
\newtheorem{example}[theorem]{Example}
\theoremstyle{remark}
\newtheorem{remark}[theorem]{Remark}

\newcommand{\PP}{\mathbb P}
\newcommand{\cO}{\mathcal O}
\newcommand{\Pic}{\operatorname{Pic}}
\newcommand{\Br}{\operatorname{Br}}
\newcommand{\Gal}{\operatorname{Gal}}
\newcommand{\Spec}{\operatorname{Spec}}
\newcommand{\Proj}{\operatorname{Proj}}
\newcommand{\sahomeo}{\simeq_{\mathrm{sa}}}
\newcommand{\sachi}{\chi_{\mathrm{sa}}}
\newcommand{\Ftwo}{\mathbb F_2}

\newcommand{\MainCriterionStatement}{%
Let $F$ be a smooth projective geometrically rational surface over a real closed field $R$.
Then $F$ is $R$-rational if and only if $F(R)$ is non-empty and semialgebraically connected.
}

\newcommand{\SpecializationStatement}{%
Let $F$ be a smooth projective geometrically rational surface over $R$.
There exists a smooth projective geometrically rational surface $F_0$ over $R_0$ such that
\[
 F(R)\sahomeo (F_0)_R(R).
\]
Moreover, there is an isomorphism $\Phi\colon\mathcal P(F)\xrightarrow{\sim}\mathcal P(F_0)$ that identifies the images of $\Pic(F)$ and $\Pic(F_0)$ in the respective geometric Picard groups.
No assumption on the existence of an $R$-point is required.
If $F$ is a del Pezzo surface, $F_0$ can be chosen to be a del Pezzo surface of the same degree.
}

\title[Rationality and specialization over real closed fields] {Rationality and simultaneous specialization for geometrically rational surfaces over real closed fields}
\author{Hayato Takagi}
\address{Graduate School of Mathematics, Nagoya University, Furocho Chikusa-ku, Nagoya, 464-8602, Japan}
\email{hayato.takagi.c6@math.nagoya-u.ac.jp}

\date{}

\hypersetup{bookmarksdepth=2}

\begin{document}
\begin{abstract}
We prove that a smooth projective geometrically rational surface over a real closed field is rational if and only if its real locus is non-empty and semialgebraically connected.
A geometric proof uses explicit first-order conditions on the anticanonical equations of del Pezzo surfaces of degrees one and two and a component count for conic fibrations.
We also establish a specialization theorem to the field of real algebraic numbers preserving both the semialgebraic homeomorphism type of the real locus after base change and the integral geometric Picard lattice with its intersection form, canonical class and Galois action.
The comparison preserves the subgroup of classes that descend to the ground field, even when the real locus is empty.
We deduce a formula for the Picard number in terms of the semialgebraic Euler characteristic and recover formulas for Picard cohomology and the Brauer group.
\end{abstract}

\maketitle
\tableofcontents

\section{Introduction}
\label{sec:introduction}

Comessatti's theorem characterizes rationality of smooth projective geometrically rational surfaces over $\mathbb R$ by the non-emptiness and connectedness of the real locus \cite{Com12}, \cite[Corollary 3.6]{Kol97}.
Over a general real closed field $R$, even an interval can be disconnected in the order topology.
Semialgebraic connectedness gives a criterion valid over every such field.

\begin{criterionintro}[Theorem~\ref{thm:main}]
\MainCriterionStatement
\end{criterionintro}

For conic fibrations over the projective line, the implication from non-emptiness and semialgebraic connectedness to rationality is recorded in \cite[Corollary 6.17(b)]{CTPS26}.
The dimension hypothesis is essential.
Colliot-Th\'el\`ene, Pirutka and Scavia construct geometrically rational threefolds over the field of real Puiseux series whose real loci are non-empty and semialgebraically connected but which are not stably rational \cite[Theorem 3.12]{CTPS26}.

Our first proof uses the classification of minimal geometrically rational surfaces \cite[Theorem 1]{Isk80}, \cite[Theorem 2.4]{CTKM08}.
The two main cases require different comparisons with the real locus.
For del Pezzo surfaces of degrees one and two, we characterize Picard number one by the reality of the geometric bitangents or tritangent planes and the sign of the branch polynomial along the corresponding sections.
The resulting first-order conditions on the coefficients distinguish the two quadratic twists whenever one of them has Picard number one.
They allow us to transfer the classical component counts \cite[Section 6]{Kol97} to arbitrary real closed fields.
For conic fibrations we use the normal form of the generic conic in \cite[Theorem 4.6, Lemma 4.7 and Section 4.8]{Kol97} to count the components on a smooth projective model.

Our second result compares surfaces over different real closed fields.
Put $C=R(\sqrt{-1})$ and let $\sigma$ denote the non-trivial element of $G=\Gal(C/R)$.
For a smooth projective geometrically rational surface $F$ over $R$, write
\[
 \mathcal P(F)=(\Pic(F_C),\cdot,K_{F_C},\sigma).
\]
An isomorphism of these data is an integral isometry preserving the canonical class and intertwining the Galois involutions.
Among the invariant classes in $\Pic(F_C)$ we also keep track of the classes represented by line bundles on $F$.
When $F(R)$ is empty this subgroup can carry additional information, as Example~\ref{ex:descent} shows.

Let $R_0=\overline{\mathbb Q}\cap\mathbb R$ be the field of real algebraic numbers, viewed as a subfield of $R$ via its unique ordered embedding, and set $C_0=R_0(\sqrt{-1})$.
Write $\sahomeo$ for a semialgebraic homeomorphism.

\begin{specializationintro}[Theorem~\ref{thm:specialization}]
\SpecializationStatement
\end{specializationintro}

The semialgebraic part of the argument uses the combination of triviality and transfer described in \cite[Section 1.1]{PR20}.
Before choosing a parameter, we spread out a common resolution of $F_C$ and $\PP^2_C$ and record two integral bases of its Picard group.
We also record the signs that measure the obstruction to descending invariant line bundles.
This yields a single specialization preserving all the stated data, even when $R$ admits no embedding into $\mathbb R$.

One application is the identity
\[
 2\rho(F)=12-K_F^2-\sachi(F(R)),
\]
where $\sachi$ denotes the semialgebraic Euler characteristic.
In a smooth projective family of geometrically rational surfaces over a base of finite type over $\mathbb Q$, the Picard number of a fiber is therefore uniformly first-order definable in the parameter (Corollary~\ref{cor:family-rank}).
Section~\ref{subsec:alternative-definability} gives an independent argument for del Pezzo surfaces of degree at most seven using the finite configuration of exceptional curves.

When $F(R)\ne\varnothing$, set $s=b_0^{\mathrm{sa}}(F(R))$ and $b_1=\dim_{\Ftwo}H^1_{\mathrm{sa}}(F(R),\Ftwo)$.
Applying Theorem~\ref{thm:specialization} to the classical formulas of Silhol \cite{Sil87}, we obtain
\[
 H^1(G,\Pic(F_C))\simeq(\mathbb Z/2)^{2s-2},
 \qquad H^2(G,\Pic(F_C))\simeq(\mathbb Z/2)^{b_1}.
\]
Remark~\ref{rem:equivariant-cohomology} explains how these formulas also follow from equivariant semialgebraic cohomology \cite{BW20}.
The first formula and the results of Colliot-Th\'el\`ene \cite[Theorems 1.1 and 1.2]{CT19} give a second proof of Theorem~\ref{thm:main}.
The equivalence of rationality, stable rationality and the vanishing of $H^1(G,\Pic(F_C))$ in the presence of a real point already follows from those results of Colliot-Th\'el\`ene.
We also obtain $\Br(F)\simeq(\mathbb Z/2)^{2s-1}$ as an abstract group in this case.

\subsection*{Organization}
Section~\ref{sec:sa} develops the semialgebraic tools used throughout the paper.
Sections~\ref{sec:low-degree} and~\ref{sec:structure} treat low degree del Pezzo surfaces and conic fibrations, respectively.
Section~\ref{sec:conclusion} gives the geometric proof of the criterion.
Section~\ref{sec:spec-foundations} proves the specialization theorem and applies it to Picard numbers, Galois cohomology, rationality and the Brauer group.

\subsection*{Acknowledgments}
The author would like to thank his advisor Sho Tanimoto for his valuable guidance and continuous encouragement.
This work was supported by JST SPRING, Grant Number JPMJSP2125.

\subsection*{AI Disclosure}
During the preparation of this manuscript, the author used ChatGPT (OpenAI) to assist with literature searches, the examination of mathematical arguments for potential errors, and the refinement of the exposition.
The author independently checked the mathematical arguments and references, reviewed and revised the resulting text, and takes full responsibility for the content of the manuscript.

\subsection*{Conventions}
Throughout, $R$ denotes a real closed field, and we set $C\coloneqq R(\sqrt{-1})$ and $G\coloneqq\Gal(C/R)=\{1,\sigma\}$.
Let $R_0\coloneqq\overline{\mathbb Q}\cap\mathbb R$ be the field of real algebraic numbers and set $C_0\coloneqq R_0(\sqrt{-1})$.
We identify $R_0$ with its image under the unique ordered embedding into $R$.
A bar denotes conjugation on $C$ and on geometric subvarieties of varieties over $R$.
We write $\Br(F)$ for the cohomological Brauer group and $\Br_0(F)$ for the image of $\Br(R)\to\Br(F)$.

A variety is an integral separated scheme of finite type over its base field.
A variety over a field $k$ is geometrically rational if it becomes rational over an algebraic closure of $k$, and stably $k$-rational if its product with some $\PP_k^n$ is $k$-rational.

A del Pezzo surface is a smooth projective geometrically integral surface $F$ with ample anticanonical divisor, and its degree is $K_F^2$.
A geometric exceptional curve on a smooth projective surface $F$ over $R$ is a smooth rational curve on $F_C$ with self-intersection $-1$.
We write $N^1(F)$ for the real vector space of numerical divisor classes and $\rho(F)\coloneqq\dim_{\mathbb R}N^1(F)$ for the Picard number.
The symbols $\sim$ and $\equiv$ denote linear and numerical equivalence of divisors, respectively.

For a semialgebraic set $S$, let $b_0^{\mathrm{sa}}(S)$ denote its number of semialgebraically connected components, with $b_0^{\mathrm{sa}}(\varnothing)=0$.
We write $S\sahomeo T$ if $S$ and $T$ are semialgebraically homeomorphic.
We use semialgebraic cohomology in the sense of \cite{DK82}, and put
\[
 b_i^{\mathrm{sa}}(S)=\dim_{\Ftwo}H^i_{\mathrm{sa}}(S,\Ftwo),
 \qquad \sachi(S)=\sum_{i\geq0}(-1)^i b_i^{\mathrm{sa}}(S).
\]
The two descriptions of $b_0^{\mathrm{sa}}$ agree.
We only use the Euler characteristic of semialgebraically compact sets.

\section{Semialgebraic connectedness and first-order transfer}
\label{sec:sa}
We equip real loci with the topology induced in affine charts by the order topology of $R$.
A subset of $R^n$ is semialgebraic if it is a finite Boolean combination of polynomial equalities and inequalities with coefficients in $R$.
A map between semialgebraic sets is semialgebraic if its graph is semialgebraic.
For real loci of varieties these notions are understood in affine charts.
A semialgebraic set is semialgebraically connected if it admits no partition into two non-empty relatively open semialgebraic subsets.
A semialgebraic set has finitely many semialgebraically connected components, each of which is relatively open and closed.
Over $\mathbb R$, these coincide with the ordinary connected components.
In particular, intervals and affine spaces over $R$ are semialgebraically connected.

We use the standard results of semialgebraic geometry over real closed fields, including the Tarski--Seidenberg theorem and semialgebraic compactness, as presented in \cite[Chapters 2 and 4]{Sch24}.
The latter notion can be characterized by the existence of a limit in the space at $0$ for every continuous semialgebraic path from $(0,1)$.
For a semialgebraic subset of an affine space, semialgebraic compactness is equivalent to being closed and bounded.
Real loci of projective varieties are semialgebraically compact, and morphisms induce continuous semialgebraic maps.
Continuous semialgebraic images of semialgebraically compact sets are semialgebraically compact, and such subsets of Hausdorff semialgebraic spaces are closed.
In particular, a morphism from a projective variety to a separated variety induces a map that takes closed semialgebraic subsets to closed semialgebraic subsets.

To count components of the real locus of a fibration, we will use the following elementary observation about maps with semialgebraically connected fibers.

\begin{lemma}[{\cite[Remark 1.5]{CTPS26}}]
\label{lem:connected-fibers}
Let $M$ and $N$ be semialgebraic spaces, and let $p:M\to N$ be a continuous semialgebraic surjective map taking closed semialgebraic subsets to closed subsets.
If its fibers are semialgebraically connected, then the inverse images of the semialgebraically connected components of $N$ are precisely the semialgebraically connected components of $M$.
In particular,
\[
b_0^{\mathrm{sa}}(M)=b_0^{\mathrm{sa}}(N).
\]
\end{lemma}

\begin{proof}
Let $T$ be a semialgebraically connected component of $N$.
Since $T$ is closed in $N$, its inverse image is closed in $M$, and the restriction $p_T:p^{-1}(T)\to T$ still takes closed semialgebraic subsets to closed subsets.
Suppose that $p^{-1}(T)=U\sqcup V$ is a separation into non-empty relatively open semialgebraic subsets.
Both $U$ and $V$ are also relatively closed.
Their images under $p_T$ are closed and semialgebraic.
Since the fibers are semialgebraically connected, these images are disjoint.
Surjectivity gives $T=p_T(U)\sqcup p_T(V)$, contradicting the semialgebraic connectedness of $T$.

Thus each $p^{-1}(T)$ is semialgebraically connected.
Since the components of $N$ form a finite partition into relatively open and closed semialgebraic subsets, their inverse images do so as well.
No semialgebraically connected subset of $M$ can meet two of these inverse images.
Hence the inverse images are exactly the components of $M$.
\end{proof}

To transfer a component count between real closed fields, the count must be expressible in a uniform first-order form.
The following proposition records this consequence of semialgebraic triviality.

\begin{proposition}
\label{thm:definable-components}
Let $\varphi(b;x)$ be a first-order formula over $\mathbb Q$ in the language of ordered rings, with parameter variables $b=(b_1,\ldots,b_m)$ and fiber variables $x=(x_1,\ldots,x_n)$.
For a real closed field $R$ and $b\in R^m$, put
\[
 S_b(R)=\{x\in R^n\mid R\models\varphi(b;x)\}.
\]
For every integer $k\geq0$ there is a first-order formula $\mathsf{Comp}_k(b)$ over $\mathbb Q$ such that
\[
 R\models\mathsf{Comp}_k(b)\quad\Longleftrightarrow\quad b_0^{\mathrm{sa}}(S_b(R))=k
\]
for every real closed field $R$ and every $b\in R^m$.
\end{proposition}

\begin{proof}
By quantifier elimination, the set
\[
 S=\{(b,x)\in R_0^{m+n}\mid R_0\models\varphi(b;x)\}
\]
is semialgebraic.
Consider the projection $p:S\to R_0^m$, $(b,x)\mapsto b$, whose fiber over $b$ is $\{b\}\times S_b(R_0)$.
By the semialgebraic triviality theorem \cite[Theorem 6.4]{DK82}, there is a finite semialgebraic partition $R_0^m=\bigsqcup_{i=1}^N T_i$ and semialgebraic homeomorphisms
\[
 h_i:p^{-1}(T_i)\xrightarrow{\sim}T_i\times F_i
\]
compatible with the projections to $T_i$.
Here we include the complement of the image of $p$ as a part with empty fibers if necessary.
For each non-empty $T_i$, we may take $F_i=S_{b^{(i)}}(R_0)$ for a point $b^{(i)}\in T_i$.
On a part with empty fibers we take $F_i=\varnothing$.

Let $R/R_0$ be any real closed extension.
For a semialgebraic set $M$ over $R_0$, write $M(R)$ for the set obtained by interpreting a defining formula over $R$.
Semialgebraic maps are extended by interpreting their graphs over $R$.
Since extensions of real closed fields are elementary, these operations are well defined.
Bijectivity, continuity in both directions and compatibility with the projections are first-order conditions on the defining graphs.
Hence the partition and the trivializations are preserved.
Thus $R^m=\bigsqcup_i T_i(R)$ and $S_b(R)\sahomeo F_i(R)$ for $b\in T_i(R)$.
By invariance of semialgebraically connected components under real closed field extensions \cite[Corollary 4.3]{DK82},
\[
 b_0^{\mathrm{sa}}(S_b(R))=b_0^{\mathrm{sa}}(F_i(R))=k_i,
\]
where $k_i\coloneqq b_0^{\mathrm{sa}}(F_i)$.
If $\tau_i(b)$ defines $T_i$ over $R_0$, the condition in question is therefore expressed uniformly by $\bigvee_{k_i=k}\tau_i(b)$, with an empty disjunction interpreted as false.
Each of the finitely many real algebraic constants occurring in this formula is uniquely definable over $\mathbb Q$.
Replacing these constants by existentially quantified variables satisfying their defining conditions gives the desired formula $\mathsf{Comp}_k(b)$ over $\mathbb Q$.
\end{proof}

The same partition works for all semialgebraic Betti numbers with $\Ftwo$ coefficients.
Indeed, \cite[Theorem 4.2]{DK82} gives
\[
 b_j^{\mathrm{sa}}(S_b(R))=b_j^{\mathrm{sa}}(F_i(R))=b_j^{\mathrm{sa}}(F_i)
 \qquad (b\in T_i(R),\ j\geq0).
\]
In particular, for a family with semialgebraically compact fibers, the condition $\sachi(S_b(R))=e$ is uniformly first-order definable over $\mathbb Q$ for every integer $e$.

The families used below are projective or weighted projective.
We pass to an affine semialgebraic realization in order to apply the preceding proposition.

\begin{corollary}
\label{lem:definable-projective}
Let $X_b$ be a family of closed subschemes of a fixed weighted projective space, defined by finitely many weighted homogeneous polynomials whose coefficients are polynomial functions of the parameters $b$ over $\mathbb Q$.
For each integer $k\geq0$, there exists a first-order formula $\mathsf{Comp}_k(b)$ over $\mathbb Q$ such that
\[
 R\models\mathsf{Comp}_k(b)\quad\Longleftrightarrow\quad b_0^{\mathrm{sa}}(X_b(R))=k
\]
for every real closed field $R$ and every parameter tuple $b$.
\end{corollary}

\begin{proof}
First consider ordinary projective space.
For a non-zero column vector $v\in R^{N+1}$ define
\[
 \mu:\PP^N(R)\longrightarrow\operatorname{Mat}_{N+1}(R),\qquad [v]\longmapsto\frac{vv^{\mathsf T}}{v^{\mathsf T}v}.
\]
Its image is the affine algebraic set of symmetric idempotent matrices of trace one.
Such a matrix has rank one, and its image determines a unique projective point.
The inverse map is semialgebraic and continuous, as can be seen locally by taking any non-zero column of the matrix as a homogeneous representative.
Thus $\mu$ is a semialgebraic homeomorphism onto its image.

If the family is given by homogeneous equations $f_j(b;v)=0$ for $1\le j\le s$, then $\mu(X_b(R))$ is defined by the first-order formula
\begin{align*}
 \Phi(b;M)\coloneqq \exists v\ \biggl[\,&\sum_r v_r^2>0\ \wedge\ \bigwedge_{j=1}^s f_j(b;v)=0\\
 &{}\wedge\ \bigwedge_{i,j=0}^N \Bigl(M_{ij}\sum_r v_r^2=v_iv_j\Bigr)\biggr].
\end{align*}
Since $X_b(R)\sahomeo\mu(X_b(R))$, Proposition~\ref{thm:definable-components} gives the required formula.

For weighted projective space let $A=\mathbb Q[b_1,\ldots,b_m]$, let $B=A[z_0,\ldots,z_N]$ with $A$ in degree zero and with the prescribed positive weights, and let $I\subseteq B$ be the homogeneous ideal generated by the defining equations.
Choose $e>0$ sufficiently divisible so that the Veronese algebra $B^{(e)}=\bigoplus_{j\geq0}B_{je}$ is generated in degree one \cite[Tag 0EGH]{Stacks}.
The monomials of weight $e$ then give a graded surjection
\[
 A[T_0,\ldots,T_M]\twoheadrightarrow (B/I)^{(e)}.
\]
Let $g_1,\ldots,g_l$ be homogeneous generators of its kernel.
The Veronese isomorphism gives a closed immersion
\[
 \Proj(B/I)\simeq\Proj((B/I)^{(e)})\hookrightarrow\PP_A^M.
\]
Since $\Proj$ commutes with base change, the specialized equations $g_j(b^0;T)=0$ cut out $X_{b^0}$ in $\PP_R^M$ for every $b^0\in R^m$.
This gives a single projective presentation for the entire family, so the ordinary projective case applies.
\end{proof}

The same construction applies to the Euler characteristic and to each Betti number.
It also applies to a projective morphism over a scheme of finite type over $\mathbb Q$ by taking projective embeddings over a finite affine open cover of the base.

Corollary~\ref{lem:definable-projective} allows conditions on the number of components to be transferred between real closed fields.
More precisely, let $\chi(b)$ and $\eta(b)$ be first-order formulas over $\mathbb Q$.
If the sentence
\[
 \forall b\,\bigl(\eta(b)\Rightarrow[\chi(b)\Longleftrightarrow\mathsf{Comp}_k(b)]\bigr)
\]
holds over $\mathbb R$, then it holds over every real closed field by completeness of the theory of real closed fields.
The same applies to implications in place of the equivalence.
In Section~\ref{sec:low-degree} we use this observation to transfer the classical component counts for del Pezzo surfaces of degrees one and two.

The reduction to minimal models and the construction of convenient models for conic fibrations both rely on the following birational invariance.

\begin{lemma}[{\cite[Theorem 3.4.12]{BCR98}}]
\label{lem:birational}
Let $X$ and $Y$ be smooth projective varieties over $R$.
If $X$ and $Y$ are $R$-birational, then
\[
b_0^{\mathrm{sa}}(X(R))=b_0^{\mathrm{sa}}(Y(R)).
\]
\end{lemma}

\begin{proof}
This is the classical birational invariance theorem for real loci over a real closed field.
See \cite[Theorem 3.4.12]{BCR98} and \cite[Lemma 1.4]{CTPS26}.
The latter result also applies to projective varieties whose real points all lie in the smooth locus.
\end{proof}

\section{Del Pezzo surfaces of degrees one and two}
\label{sec:low-degree}

We first recall the relation between numerical divisor classes over $R$ and over $C$.
For a smooth projective surface $F$ over $R$, let $p\colon F_C\to F$ be the natural projection.
Pullback induces an isomorphism
\[
 p^*\colon N^1(F)\xrightarrow{\sim}N^1(F_C)^G.
\]
Indeed, pullback and pushforward respect numerical equivalence by the projection formula, and
\[
 p_*p^*=2\operatorname{id}_{N^1(F)},
 \qquad
 p^*p_*=\operatorname{id}_{N^1(F_C)}+\sigma.
\]
Thus $p^*$ is injective, and every invariant class $\alpha$ is the pullback of $\frac12p_*\alpha$.
This identification does not require the descent of individual invariant line bundles.

We recall the standard anticanonical models and the description of the exceptional curves, in the form needed below (cf.~\cite[Sections 6.1 and 6.6]{Kol97}, \cite[Chapter 8]{Dol12}).

\subsection{Anticanonical models and contact sections}
In degree two, the anticanonical ring has three generators of degree one and one of degree two, with a single relation of degree four.
In degree one, the generator weights are $1,1,2,3$, with a single relation of degree six.
These geometric descriptions hold over $R$ as follows.
In each degree, choose generators over $R$ by lifting a basis of the quotient of the corresponding space of anticanonical sections by the subspace generated by products of sections of lower degree.
Cohomology of a line bundle commutes with extension of the ground field, as do these quotients.
After base change to $C$ the chosen elements are therefore generators of the indicated weights.
The induced graded homomorphism from the weighted polynomial ring is surjective, since it becomes surjective after the faithfully flat extension $C/R$.
Its kernel likewise becomes the principal ideal of the geometric relation.
In the degree of that relation the kernel has dimension one over $R$.
A non-zero element generates the whole kernel by faithful flatness.
The relation is quadratic in the last generator, with a non-zero scalar leading coefficient.
Dividing by this coefficient and completing the square yields the following equations.
Since $\omega_F^{-1}$ is ample, $F$ is recovered as the $\Proj$ of its anticanonical section ring.

\smallskip\noindent
\emph{Degree two.}
We have
\[
 F=V_+(u^2-f_4(x_0,x_1,x_2))\subset\PP_R(1,1,1,2),
\]
where $f_4$ is a homogeneous quartic defining a smooth plane curve $D$.
The anticanonical morphism $\pi:F\to\PP_R^2$ is the double cover branched along $D$.
A geometric bitangent of $D$ is a line $\ell$ such that $f_4|_\ell$ is the square of a non-zero quadratic form over $C$.
This definition includes hyperflex lines.
Its inverse image is a pair of exceptional curves $E,E'$ mapping isomorphically onto $\ell$.
Indeed, over $C$ write $f_4|_\ell=q^2$ with $q$ a non-zero quadratic section.
The two equations $u=q$ and $u=-q$ define graphs over $\ell\simeq\PP_C^1$ and give the two distinct components of the inverse image.
Because $\omega_{F_C}^{-1}\simeq\pi_C^*\mathcal O_{\PP^2_C}(1)$, each has anticanonical degree one.
The adjunction identity $-2=E^2+K_{F_C}\cdot E$ gives $E^2=-1$, and similarly for $E'$.
Conversely, if $E$ is a geometric exceptional curve, the degree formula for the finite morphism to its image is
\[
 1=(-K_{F_C})\cdot E=\deg(\pi|_E)\deg(\pi(E)).
\]
Thus $\pi(E)$ is a line and the finite morphism of degree one to that smooth line is an isomorphism.
Write $\ell=\pi(E)$ and identify $E$ with $\ell$.
The coordinate $u$ restricts to a section $q$ of $\mathcal O_\ell(2)$ satisfying $q^2=f_4|_\ell$.
Since the smooth plane quartic contains no line, $q$ is non-zero.
Thus $\ell$ is a bitangent.

\smallskip\noindent
\emph{Degree one.}
We have
\[
 F=V_+(w^2-f_6(s,t,v))\subset\PP_R(1,1,2,3),
\]
where $f_6$ has weighted degree six and its $v^3$ coefficient is non-zero.
The linear system $|-2K_F|$ defines a finite morphism $\pi\colon F\to Q$ of degree two onto the split quadric cone
\[
 Q=V_+(x_1^2+x_2^2-x_3^2)\subset\PP_R^3,
 \quad [s:t:v:w]\longmapsto[v:s^2-t^2:2st:s^2+t^2].
\]
Let $o=[1:0:0:0]$ be the vertex of $Q$.
The coordinates $s^2,st,t^2,v$ generate the second Veronese subring of $R[s,t,v]$, so $f_6$ defines a cubic section $D$ of $Q$.
The coefficient of $v^3$ is non-zero, hence $o\notin D$.
On $Q\setminus\{o\}$ the charts $s\ne0$ and $t\ne0$ exhibit $\pi$ as a finite flat double cover branched along $D$, which is smooth since $F$ is smooth.
The fiber over $o$ is supported at the unique base point of $|-K_F|$.
The morphism is also non-\'etale there, since $F$ is smooth and $Q$ is singular at $o$.
Thus the branch locus is $D\cup\{o\}$, with divisorial part $D$.

Every plane avoiding $o$ has a unique normalized equation
\[
 H_h:\ x_0+a x_1+b x_2+c x_3=0,\qquad h=(a,b,c)\in C^3.
\]
Set
\begin{equation}\label{eq:qh}
 q_h(s,t)=a(s^2-t^2)+2bst+c(s^2+t^2),\qquad
 T_{f,h}(s,t)=f_6(s,t,-q_h(s,t)).
\end{equation}
The section $Q_C\cap H_h$ is a smooth conic parametrized by $[s:t]\mapsto[-q_h(s,t):s^2-t^2:2st:s^2+t^2]$.
We call $H_h$ a geometric tritangent plane if $T_{f,h}$ is the square of a non-zero binary cubic over $C$, allowing contact multiplicities.
The inverse image of the conic is then the union of the two graphs $w=\pm Q_3(s,t)$ on $v=-q_h(s,t)$, where $Q_3^2=T_{f,h}$ over $C$.
Since the conic avoids the vertex, these graphs are isomorphic to $\PP_C^1$ via the displayed parametrization.
The hyperplane degree of the conic is two and $\pi^*\mathcal O_Q(1)\simeq\mathcal O_F(-2K_F)$, so each graph has anticanonical degree one.
Adjunction gives self-intersection $-1$ as in degree two.

Conversely, an exceptional curve $E$ has degree two with respect to $-2K_{F_C}$.
The degree formula gives
\[
 2=(-2K_{F_C})\cdot E=\deg(\pi|_E)\deg(\pi(E)).
\]
Thus its image under the finite morphism $\pi$ is either a line with mapping degree two or an integral conic with mapping degree one.
In the former case the line is a ruling of the cone.
Away from the vertex it corresponds to a fixed ratio $[s:t]$, so a non-zero linear form in $s,t$ vanishes on a dense open subset of $E$ and hence on all of $E$.
Its zero divisor is an effective anticanonical divisor $A$ containing $E$.
Write $A=E+B$ with $B$ effective.
As
\[
 (-K_{F_C})\cdot A=(-K_{F_C})\cdot E=1,
\]
we have $(-K_{F_C})\cdot B=0$.
Since $-K_{F_C}$ is ample, it has strictly positive intersection with every non-zero effective divisor.
Thus $B=0$.
This is impossible since $A^2=1$ but $E^2=-1$.

The image must therefore be an integral plane conic, which is necessarily smooth over $C$.
Its plane avoids the vertex, since any plane through the vertex cuts out a reducible or non-reduced conic over $C$.
The geometric branch curve is integral because it is a smooth connected projective complete intersection.
Since it has degree six, it cannot contain this conic.
The finite morphism of degree one from $E$ to the smooth conic is an isomorphism.
Via the parametrization of the conic, the coordinate $w$ on $E$ gives a section $Q_3$ of $\mathcal O_{\PP_C^1}(3)$.
Indeed, on the two standard charts it is represented by $w/s^3$ and $w/t^3$, respectively.
The equation of $F$ gives $Q_3^2=T_{f,h}\ne0$, so the plane is tritangent.

In either degree, a \emph{contact section} will mean a geometric bitangent line or the conic cut out by a geometric tritangent plane, respectively.
Every geometric exceptional curve belongs to a unique pair above a contact section.
Writing $n=2/d$, the two members of such a pair satisfy
\begin{equation}\label{eq:pairs}
 E+E'\sim -nK_{F_C},\qquad E\cdot E'=1+\frac{2}{d}.
\end{equation}
Indeed, the scheme-theoretic inverse image of the contact section is the sum of the two distinct curves, each with multiplicity one at its generic point, and is the pullback of a hyperplane divisor.
Squaring the resulting class gives $-2+2E\cdot E'=n^2d=4/d$.
The two curves are exchanged by the deck involution (Geiser or Bertini, respectively).
In the coordinates above the restrictions to real contact sections have even degree, so their signs on real points are independent of the choice of non-zero homogeneous representative.

The relation between the two exceptional curves above each contact section allows us to express Picard number one in terms of the defining equations.
The following theorem combines this characterization with the classical component counts.

\begin{theorem}
\label{thm:low-degree-components}
Let $F$ be a del Pezzo surface of degree $d\in\{1,2\}$ over $R$, given in the corresponding anticanonical model above.
The following conditions are equivalent.
\begin{enumerate}[label=\textup{(\roman*)}]
\item $\rho(F)=1$.
\item Conjugation exchanges the two exceptional curves above every geometric contact section.
\item All geometric bitangents (if $d=2$) or tritangent planes (if $d=1$) are defined over $R$, and the restriction of the corresponding branch polynomial $f_4$ or $f_6$ to each contact section is non-positive on its real locus.
\item $b_0^{\mathrm{sa}}(F(R))=4$ if $d=2$, and $b_0^{\mathrm{sa}}(F(R))=5$ if $d=1$.
\end{enumerate}
Moreover, the conditions in \textup{(iii)} and \textup{(iv)} are uniformly first-order definable over $\mathbb{Q}$ in the respective smooth anticanonical coefficient families.
\end{theorem}

We prove Theorem~\ref{thm:low-degree-components} in the next three subsections.

\subsection{The geometric equivalences}
We first prove the equivalence of \textup{(i)}, \textup{(ii)} and \textup{(iii)} over $R$.
The argument uses only intersection theory and the description of the exceptional curves above (cf.~\cite[Theorems 6.3 and 6.8]{Kol97}).

Put $H=-K_{F_C}$ and $n=2/d$.
Assume \textup{(i)}.
For any geometric exceptional curve $E$, let $E'$ be its partner above the same contact section.
Since $N^1(F_C)^G=\mathbb R H$, the class of $E+\overline E$ is proportional to $H$.
Intersecting with $H$ and using \eqref{eq:pairs}, we obtain
\[
 E+\overline E\equiv nH\equiv E+E'.
\]
Hence $\overline E\equiv E'$.
If these curves were distinct, their intersection number would be non-negative, whereas $\overline E\cdot E'=(E')^2=-1$.
Thus $\overline E=E'$, proving \textup{(ii)}.

Conversely, assume \textup{(ii)} and let $M\in N^1(F_C)^G$.
For every geometric exceptional curve $E$ we have
\[
 2M\cdot E=M\cdot(E+\overline E)=nM\cdot H.
\]
As $H\cdot E=1$, the class $M-(M\cdot H)H/d$ is orthogonal to every exceptional curve.
These curves span $N^1(F_C)$.
Indeed, in a presentation as the blow-up of $\PP_C^2$ at $9-d$ points in general position, their classes include the exceptional classes $e_i$ and the class $h-e_1-e_2$ of the strict transform of a line, where $h$ is the pullback of a line.
They therefore span $h,e_1,\ldots,e_{9-d}$.
Non-degeneracy of the intersection pairing gives $M=(M\cdot H)H/d$.
Thus $\rho(F)=1$.

It remains to compare \textup{(ii)} and \textup{(iii)}.
If conjugation exchanges the two curves above a contact section, their common image is defined over $R$ since $\pi$ is defined over $R$.
In degree one the plane spanned by the image is then defined over $R$ as well.
On a real contact section the parametrizations above give a real binary form $P$ of degree $2r$, where $r=2$ or $3$.
Write $P=Q^2$ over $C$ with $Q\ne0$.
Since $\overline Q^2=Q^2$, we have $\overline Q=Q$ or $\overline Q=-Q$.
In the first case $Q$ is real, and in the second $Q/\sqrt{-1}$ is real.
Thus $P=cq^2$ for a non-zero real binary form $q$ and $c\in\{1,-1\}$.

The two graphs over this section have last coordinate $\pm\sqrt{c}\,q$.
Since $q$ is real, conjugation fixes the two graphs individually if $c>0$, and exchanges them if $c<0$.
In the latter case $P$ is non-positive on the real section.
Conversely, if $P$ is non-positive everywhere there, choose a real point at which $q$ is non-zero.
Such a point exists since $R$ is infinite and $q$ is a non-zero binary form.
Then $c<0$.
This proves \textup{(ii)}$\Leftrightarrow$\textup{(iii)}.

\subsection{Explicit first-order conditions}
We now express \textup{(iii)} by a first-order formula in each coefficient family.
All formulas are in the language of ordered rings with rational constants.
To make this precise, identify $C$ with $R^2$ via $a+\sqrt{-1}b\leftrightarrow(a,b)$, with addition componentwise and multiplication $(a,b)(c,d)=(ac-bd,ad+bc)$.
Complex equality is equality of both coordinates, and reality is vanishing of the second coordinate.
Thus quantification over complex coefficients is simply quantification over finitely many real coordinates.

\smallskip\noindent
\emph{Degree two.}
Let $y$ be the 15 coefficients of a ternary homogeneous quartic $f_y\in R[x_0,x_1,x_2]_4$, and set $X_y=V_+(u^2-f_y)\subset\PP_R(1,1,1,2)$.
Write $\mathsf{Sm}_2(y)$ for the condition that $V_+(f_y)\subset\mathbb P^2_C$ is a smooth quartic.
Equivalently,
\[
 \mathsf{Sm}_2(y)\coloneqq \neg\exists p\in C^3\setminus\{0\}:\quad
 f_y(p)=\partial_{x_0}f_y(p)=\partial_{x_1}f_y(p)=\partial_{x_2}f_y(p)=0.
\]
This is first-order by the Jacobian criterion and excludes the zero polynomial.
The surface $X_y$ is smooth because the branch curve of the double cover $\pi\colon X_y\to\PP_R^2$ is smooth.
It is geometrically integral since the smooth quartic $f_y$ has no repeated irreducible factor over $C$ and is therefore not a square in $C(x_0,x_1,x_2)$.
The canonical bundle formula for double covers gives
\[
 \omega_{X_y}^{-1}\simeq\pi^*\mathcal O_{\PP_R^2}(1).
\]
Since $\pi$ is finite of degree two, this line bundle is ample and has self-intersection two.
Thus $X_y$ is a del Pezzo surface of degree two.
Conversely, every model of degree two described above satisfies this condition.

A geometric line is represented by $\ell=(\ell_0,\ell_1,\ell_2)\in C^3\setminus\{0\}$, modulo $C^\times$.
Define $\mathsf{Bit}_y(\ell)$ by
\[
 \exists q\in C[x_0,x_1,x_2]_2\ \exists r\in C[x_0,x_1,x_2]_3:
 \quad f_y=q^2+(\ell_0x_0+\ell_1x_1+\ell_2x_2)r.
\tag{$\ast_2$}
\]
All quantifiers range over finite coefficient tuples, and polynomial identities are finite systems of polynomial equations.
Thus $\mathsf{Bit}_y$ is first-order.
When $\mathsf{Sm}_2(y)$ holds, $(\ast_2)$ is equivalent to the restriction of $f_y$ to the line being a non-zero square over $C$.
One implication follows by restriction to the line.
For the converse, every quadratic form on the line extends to the plane.
The difference $f_y-q^2$ then belongs to the principal homogeneous ideal generated by the line equation, so its quotient by that equation has degree three.
Smoothness excludes a line contained in the quartic.
This is exactly bitangency, including contact multiplicities.
This is the usual equation for a bitangent, expressed without choosing a chart of the dual projective plane (cf.~\cite[Section 2]{PSV11}).

The reality and non-positivity requirements are jointly expressed by the formula
\begin{align*}
\mathsf A_2(y)\coloneqq {}&\bigl[\forall\ell\in C^3\setminus\{0\},\
 \mathsf{Bit}_y(\ell)\Rightarrow
 (\exists\lambda\in C^\times\ \exists L\in R^3\setminus\{0\}:\ell=\lambda L)\bigr]\\
 &{}\wedge\bigl[\forall L\in R^3\setminus\{0\},\ \mathsf{Bit}_y(L)\Rightarrow
 (\forall p\in R^3:\ L(p)=0\Rightarrow f_y(p)\le0)\bigr].
\end{align*}
In the second line $L(p)$ denotes the linear form with coefficient vector $L$.
All vector and polynomial quantifiers abbreviate finitely many scalar quantifiers.

\smallskip\noindent
\emph{Degree one.}
Let $y$ be the 16 coefficients of a weighted homogeneous sextic $f_y(s,t,v)$ of weights $(1,1,2)$, and put
\[
 X_y=V_+(w^2-f_y(s,t,v))\subset\mathbb P_R(1,1,2,3).
\]
Write
\[
 f_y=a_yv^3+b_{2,y}(s,t)v^2+b_{4,y}(s,t)v+b_{6,y}(s,t),
\]
where $b_{j,y}$ is homogeneous of degree $j$.
Set $G_y=w^2-f_y$.
Define
\[
\begin{aligned}
 \mathsf{Sm}_1(y)\coloneqq {}&(a_y\ne0)\wedge\bigl(\neg\exists z\in C^4\setminus\{0\}:\ {}\\
 &\quad G_y(z)=\partial_sG_y(z)=\partial_tG_y(z)
       =\partial_vG_y(z)=\partial_wG_y(z)=0\bigr).
\end{aligned}
\]
Both conditions are first-order.
The first ensures that $X_y$ avoids the coordinate points $[0:0:1:0]$ and $[0:0:0:1]$, the only singular points of $\PP(1,1,2,3)$.
Indeed the defining equation at the former would require $a_y=0$, and the latter never satisfies it.
Over their complement, the action of $\mathbb G_m$ with the given weights on non-zero affine tuples defines a torsor.
On the open sets where $s$ or $t$ is non-zero, that coordinate is an invertible homogeneous element of weight one.
On the open set where both $v$ and $w$ are non-zero, the quotient $w/v$ has the same property.
In each localization, such an element $r$ identifies the graded ring with $A_0[r,r^{-1}]$, where $A_0$ is its degree zero part.
This gives a local trivialization of the torsor.
Restricting to the hypersurface gives the corresponding torsor from its punctured affine cone.
The Jacobian criterion in affine space says that the second condition is exactly smoothness of this punctured cone.
The quotient is smooth by descent along the smooth surjective torsor.
By weighted adjunction and the weighted intersection formula \cite{Dol82},
\[
 \omega_{X_y}^{-1}\simeq\cO_{X_y}(1),\qquad
 K_{X_y}^2=\frac{6}{1\cdot1\cdot2\cdot3}=1.
\]
The line bundle $\mathcal O_{X_y}(1)$ is ample because a sufficiently divisible positive tensor power is very ample.
Since $f_y$ has odd degree in $v$, it cannot be a square in $C(s,t,v)$.
Thus $w^2-f_y$ is irreducible over $C(s,t,v)$ and hence, by Gauss's lemma, in $C[s,t,v,w]$.
It follows that $X_y$ is geometrically integral.
Consequently, $\mathsf{Sm}_1(y)$ implies that $X_y$ is a smooth del Pezzo surface of degree one.
Conversely, every model obtained in Section~\ref{sec:low-degree} satisfies $a_y\ne0$ and the cone smoothness condition, by the same torsor description.

We use the normalized equation of $H_h$ and the binary sextic in \eqref{eq:qh}.
For $h=(a,b,c)\in C^3$ put $T_{y,h}=f_y(s,t,-q_h(s,t))$.
Its coefficients are polynomial in $y,a,b,c$.
Define $\mathsf{Tri}_y(h)$ by
\[
 \exists\,Q\in C[s,t]_3\setminus\{0\}:
 \quad T_{y,h}=Q^2.
\tag{$\ast_1$}
\]
Because $C$ is algebraically closed, this is equivalent to $T_{y,h}$ being a non-zero scalar multiple of a cubic square.
When $\mathsf{Sm}_1(y)$ holds, this is exactly the tritangent condition.
The equation expressing that the binary sextic is a square is familiar from tritangent computations (cf.~\cite[Section 4]{KRSS18}).
It is first-order, being an equality of seven coefficients.
The normalized plane is defined over $R$ if and only if $a,b,c\in R$, since the coefficient of $x_0$ is normalized to one.
The reality and non-positivity requirements are therefore expressed by
\begin{align*}
\mathsf A_1(y)\coloneqq {}&\bigl[\forall h\in C^3,\ \mathsf{Tri}_y(h)\Rightarrow h\in R^3\bigr]\\
 &{}\wedge\bigl[\forall h\in R^3,\ \mathsf{Tri}_y(h)\Rightarrow
 (\forall(s,t)\in R^2:\ T_{y,h}(s,t)\le0)\bigr].
\end{align*}
Both sign conditions are independent of the projective representative, since the relevant degree is even.
The formulas $\mathsf A_1$ and $\mathsf A_2$ thus express condition \textup{(iii)} of Theorem~\ref{thm:low-degree-components} as uniform first-order conditions on the anticanonical coefficients.

\subsection{Transfer of the classical classification}
\label{subsec:transfer-classification}
For $d=1,2$ let $X_y$ denote the corresponding weighted hypersurface, and $\mathsf{Sm}_d(y)$ and $\mathsf A_d(y)$ the formulas just constructed.
By Corollary~\ref{lem:definable-projective}, the equality $b_0^{\mathrm{sa}}(X_y(R))=k$ is represented by a formula $\mathsf{Comp}_{d,k}(y)$ over $\mathbb Q$.

We first relate the Picard number to the Euler characteristic over $\mathbb R$.
This will allow us to use both columns of the classical classification tables without choosing a sign for the branch polynomial.
For any smooth projective geometrically rational surface $X$ over $\mathbb R$ we have
\begin{equation}\label{eq:real-euler-rank}
 \chi(X(\mathbb R))=12-K_X^2-2\rho(X).
\end{equation}
Indeed, choose a finite equivariant triangulation of $X(\mathbb C)$ for complex conjugation \cite{Ill78}.
After barycentric subdivision every simplex preserved by conjugation is fixed pointwise.
The alternating trace of conjugation on the rational simplicial cochains therefore equals the Euler characteristic of the fixed locus $X(\mathbb R)$.
The same alternating trace can be computed on cohomology.

Geometric rationality gives vanishing of the odd cohomology and of $H^i(X_{\mathbb C},\mathcal O_{X_{\mathbb C}})$ for $i=1,2$.
The exponential sequence and GAGA identify $\Pic(X_{\mathbb C})$ with $H^2(X(\mathbb C),\mathbb Z(1))$ via the first Chern class, compatibly with conjugation.
Thus the trace on untwisted $H^2$ is the negative of the trace on $\Pic(X_{\mathbb C})$.
Conjugation preserves orientation in complex dimension two, so the contributions from $H^0$ and $H^4$ are both one.
Writing $\sigma$ for conjugation on the Picard group, we obtain
\[
 \chi(X(\mathbb R))
 =2-\operatorname{tr}\bigl(\sigma\mid\Pic(X_{\mathbb C})\otimes\mathbb Q\bigr)
 =2-2\rho(X)+\operatorname{rank}_{\mathbb Z}\Pic(X_{\mathbb C}).
\]
Indeed, linear and numerical equivalence agree on $X_{\mathbb C}$, so the invariant subspace of $\Pic(X_{\mathbb C})\otimes\mathbb Q$ has dimension $\rho(X)$ by the pullback calculation at the beginning of this section.
The blow-up formulas give $\operatorname{rank}_{\mathbb Z}\Pic(X_{\mathbb C})=10-K_X^2$, proving \eqref{eq:real-euler-rank}.

Now suppose $\mathsf{Sm}_d(y)$ holds over $\mathbb R$.
By \eqref{eq:real-euler-rank}, we have $\rho(X_y)=1$ exactly when $\chi(X_y(\mathbb R))=10-d$.
Considering both twists in \cite[Propositions 6.2 and 6.7]{Kol97} gives the following complete list of real loci with these Euler characteristics, up to homeomorphism.
\[
 \begin{array}{c|c|c|c}
 d & X_y(\mathbb R) & \chi(X_y(\mathbb R)) & b_0(X_y(\mathbb R))\\
 \hline
 2 & \displaystyle\bigsqcup_{j=1}^4 S^2 & 8 & 4\\[3pt]
 1 & \displaystyle\mathbb{RP}^2\sqcup\bigsqcup_{j=1}^4 S^2 & 9 & 5
 \end{array}
\]
The same tables show that these are the only types with $6-d$ components in their respective degrees.
By \textup{(i)}$\Leftrightarrow$\textup{(iii)}, $\mathsf A_d(y)$ is therefore equivalent to the stated component count over $\mathbb R$.

It follows that the first-order sentences
\[
 \forall y\,\bigl(\mathsf{Sm}_d(y)\ \Longrightarrow\
 [\mathsf A_d(y)\ \Longleftrightarrow\ \mathsf{Comp}_{d,6-d}(y)]\bigr),\quad d=1,2,
\]
hold over $\mathbb R$.
They quantify only over field elements, so completeness of the theory of real closed fields gives the same sentences over $R$.
Every del Pezzo surface of the indicated degree admits one of the models considered above.
Interpreting the two formulas on this model proves \textup{(iii)}$\Leftrightarrow$\textup{(iv)} and completes the proof of Theorem~\ref{thm:low-degree-components}.\qed

\medskip
The coefficient criterion itself is independent of the transfer of the classification.

\begin{corollary}
\label{cor:rank-definable}
In the smooth anticanonical coefficient families in degrees one and two, the condition $\rho(X_y)=1$ is first-order definable over $\mathbb Q$.
It is given explicitly by $\mathsf A_d(y)$ on the locus defined by $\mathsf{Sm}_d(y)$.
\end{corollary}

\begin{proof}
This follows from the equivalence \textup{(i)}$\Leftrightarrow$\textup{(iii)} of Theorem~\ref{thm:low-degree-components} and the coefficient formulas above.
\end{proof}

If one twist has Picard number one, the sign condition in $\mathsf A_d$ singles it out.
In fact the opposite twist then has a particularly simple description.

\begin{corollary}[{cf.~\cite[Theorems 6.3 and 6.8]{Kol97}}]
\label{cor:twist}
If $F$ satisfies the equivalent conditions of Theorem~\ref{thm:low-degree-components}, the opposite quadratic twist of its anticanonical double cover (obtained by replacing $f_4$ or $f_6$ by its negative) is the blow-up of $\PP^2_R$ at $9-d$ distinct $R$-points in general position.
In particular the twist is $R$-rational.
\end{corollary}

\begin{proof}
Write $F'$ for the opposite twist and let $\iota$ denote the deck involution of $F_C$.
Multiplying the last weighted coordinate by $\sqrt{-1}$ defines an isomorphism $\psi:F'_C\to F_C$.
Its conjugate is $\iota\circ\psi$, so, under this identification, the Galois action on the geometric exceptional curves of $F'$ is $\iota\circ\sigma$.
By Theorem~\ref{thm:low-degree-components}(ii), both factors exchange the two members of each pair, so their composite fixes every exceptional curve individually.
Thus all these exceptional curves of $F'_C$ are defined over $R$.

Choose $9-d$ pairwise disjoint geometric exceptional curves giving a blow-down $F'_C\to\PP^2_C$, using the standard geometric presentation of a del Pezzo surface.
Because each curve is invariant, the conjugate blow-down contracts exactly the same curves.
Uniqueness of their simultaneous contraction supplies the descent isomorphism on the target, and uniqueness also gives the cocycle condition.
Effective Galois descent (using the norm of an ample line bundle to obtain projective descent data) yields a morphism from $F'$ to a form of $\PP^2_R$.
The distinct contracted points are individually fixed by conjugation, hence are $R$-points.
Thus the target is split.
Alternatively, the target is necessarily split, since the Brauer class of a Severi--Brauer surface is annihilated by $3$, whereas $\Br(R)\simeq \mathbb{Z}/2\mathbb{Z}$.
The morphism is the blow-up of those points.
Indeed, this holds after base change to $C$, and the description descends by the universal property of the blow-up and faithful flatness.
The points are in general position because the geometric blow-up is del Pezzo.
This proves the assertion.
\end{proof}

Corollary~\ref{cor:twist} determines the Picard number of the opposite quadratic twist when $\rho(F)=1$.
The relation between the Picard numbers of the two twists holds more generally.

\begin{remark}
Let $F$ be a del Pezzo surface of degree $d\in\{1,2\}$ and let $F'$ be the opposite quadratic twist of its anticanonical double cover.
Then
\[
 \rho(F)+\rho(F')=11-d.
\]
Indeed, putting $H\coloneqq-K_{F_C}$, the exceptional pairs and the spanning property of the exceptional curves show that the deck involution acts on $\Pic(F_C)\otimes_{\mathbb Z}\mathbb Q$ by
\[
 x\longmapsto\frac{2(x\cdot H)}{d}H-x.
\]
It therefore fixes $\mathbb QH$ and acts as $-1$ on $H^\perp$.
Twisting composes conjugation with this involution, so the invariant and anti-invariant subspaces of conjugation on $H^\perp$ are interchanged.
The dimension of $H^\perp$ is $9-d$.
The asserted equality follows.
\end{remark}

For the classification of Galois actions on the geometric Picard groups of del Pezzo surfaces over real closed fields, see also \cite[Section 4.3.8, Remark 4.27]{KMSU25}.

\subsection{An alternative approach to first-order definability}
\label{subsec:alternative-definability}
For del Pezzo surfaces of degree at most seven one can recover the Picard number from the finite configuration of exceptional curves with its Galois action.
We explain this construction to compare it with the explicit conditions $\mathsf A_d$.

Let $S$ be a scheme of finite type over $\mathbb Q$ and let $f:\mathcal X\to S$ be a smooth projective family of del Pezzo surfaces of fixed degree $1\le d\le7$.
For questions about real parameters we may replace $S$ by its reduction and work on a finite affine open cover.
We use the anticanonical embeddings of \cite[Section 4.1]{JL15}, into $\PP^d$ for $d\ge3$ and into the weighted projective spaces of Section~\ref{sec:low-degree} for $d=1,2$.

To see that such presentations exist locally, put $\mathcal A_j=f_*(\omega_{\mathcal X/S}^{-j})$.
For $j>0$, Kodaira vanishing on the geometric fibers, Riemann--Roch and cohomology and base change show that $\mathcal A_j$ is locally free and its formation commutes with base change.
For each generator degree $j$ the multiplication map
\[
 \bigoplus_{a=1}^{j-1}\mathcal A_a\otimes\mathcal A_{j-a}\longrightarrow\mathcal A_j
\]
has constant rank by the geometric description of the anticanonical ring.
Its cokernel is locally free since the base is reduced.
After shrinking, choose lifts of bases of these cokernels in the finitely many generator degrees.
They generate the relative anticanonical ring by Nakayama's lemma applied in each degree.
Taking relative $\Proj$ gives the desired embeddings.
On each chart we thus obtain, by pullback from \cite[Lemma 4.3]{JL15}, a finite \'etale scheme $\mathcal L\to S$ parametrizing the geometric exceptional curves.
In particular, its geometric fibers consist of a fixed number $N_d$ of points.
Using finitely many affine charts defined over $\mathbb Q$ and the interpretation $C=R^2$, one can describe the points of each geometric fiber and the permutation induced by conjugation by first-order formulas.

The pairwise intersection numbers of the corresponding exceptional curves are also first-order definable.
Indeed, let $\mathcal U\subseteq\mathcal X\times_S\mathcal L$ be the universal exceptional curve.
Over the complement of the diagonal in $\mathcal L\times_S\mathcal L$, the scheme-theoretic intersection of the two pullbacks of $\mathcal U$ is proper with zero-dimensional or empty geometric fibers, and hence is finite over this complement.
On an affine chart $\Spec A$ of the base, let $B$ be the coordinate algebra of the finite intersection scheme over that chart.
Since $A$ is Noetherian and $B$ is finite over $A$, we can choose a finite presentation
\[
 A^m\xrightarrow{M}A^n\longrightarrow B\longrightarrow0.
\]
At a geometric point $p:\Spec\Omega\to\Spec A$, with $\Omega$ algebraically closed, the length of the corresponding intersection is
\[
 \dim_\Omega(B\otimes_A\Omega)
 =n-\operatorname{rank}M(p).
\]
Thus each possible fiber length is characterized by the vanishing and non-vanishing of minors.
Since the intersection number of two distinct exceptional curves equals the length of their scheme-theoretic intersection, and the self-intersection of an exceptional curve is always $-1$, all pairwise intersection numbers are uniformly first-order definable.

Now let $F=\mathcal X_y$ be the fiber over $y\in S(R)$, enumerate the geometric exceptional curves as $E_1,\ldots,E_{N_d}$, and put
\[
 D_i=E_i+\sigma(E_i).
\]
The classes of the $E_i$ span $N^1(F_C)$ by the standard geometric description of del Pezzo surfaces.
Applying the averaging operator $(1+\sigma)/2$, we see that the classes of the $D_i$ span $N^1(F_C)^G$.
Moreover, the intersection form is non-degenerate on this invariant subspace, since the two eigenspaces of $\sigma$ are orthogonal and the intersection form on $N^1(F_C)$ is non-degenerate.
Consequently, using $N^1(F)\simeq N^1(F_C)^G$, we obtain
\[
 \rho(F)=\operatorname{rank}
 \bigl(D_i\cdot D_j\bigr)_{1\leq i,j\leq N_d}.
\]

This is the same calculation as in \cite[Algorithm 3.1, Step V]{DEJ14}, where it is used for degrees at most five.
The argument above also applies in degrees six and seven.
Since $N_d$ is fixed, the enumeration of exceptional curves and the permutation induced by conjugation can be expressed using finitely many first-order variables, by requiring that the listed curves be distinct and exhaust the geometric fiber.
The entries of the intersection matrix of the $D_i$ are determined by the pairwise intersection numbers of the exceptional curves and this permutation.
Its rank is determined by minors.
Thus, for every fixed $r$, the condition $\rho(\mathcal X_y)=r$ is uniformly first-order definable over $\mathbb Q$.
This calculation with numerical divisor classes applies even when $F(R)=\varnothing$.

This argument works for every Picard number in degrees at most seven.
The conditions $\mathsf A_d$ in degrees one and two detect Picard number one directly from the equations without reconstructing the intersection matrix.
Corollary~\ref{cor:family-rank} below gives a different proof of definability that also applies to surfaces with infinitely many exceptional curves.

\section{The conic fibration case}
\label{sec:structure}

Following \cite[Definition 4.1]{Kol97}, we use the term \emph{conic fibration} for a dominant morphism $f:X\to B$ from a smooth projective surface to a smooth projective geometrically integral curve whose generic fiber is a smooth conic over $R(B)$.
No assumption of relative minimality is imposed.

We adapt the normal form in \cite[Theorem 4.6 and its proof]{Kol97} to count the semialgebraically connected components of the real locus on an explicit smooth projective model.
This count gives a direct proof of Corollary~\ref{cor:conic-rational}.

\begin{proposition}
\label{prop:conic-components}
Let $X$ be a smooth projective surface over $R$ admitting a conic fibration $f:X\to\PP_R^1$.
After a change of coordinate on the base, the generic fiber of $f$ is isomorphic over $R(t)$ to a conic of the form
\begin{equation}\label{eq:conic-normal-form}
 x^2+y^2=cP(t)z^2,\qquad
 P(t)=\prod_{j=1}^{2m}(t-a_j),
\end{equation}
where $m\geq0$, $c\in R^\times$, and $a_1<\cdots<a_{2m}$ are elements of $R$ (with $P=1$ when $m=0$).
For any such normal form, one has
\begin{equation}\label{eq:conic-component-count}
 b_0^{\mathrm{sa}}(X(R))=
 \begin{cases}
  m & \text{if } m>0,\\
  1 & \text{if } m=0 \text{ and } c>0,\\
  0 & \text{if } m=0 \text{ and } c<0.
 \end{cases}
\end{equation}
\end{proposition}

\begin{proof}
Put $k=R(t)$ and denote the generic conic by $Q$.
We first show that $Q$ is isomorphic over $k$ to a conic of the form $x^2+y^2=g(t)z^2$, with $g\in k^\times$.
If $Q(k)\ne\varnothing$, then $Q\simeq_k\PP^1_k$, and we may take $g=1$.
Otherwise, let $q$ be the non-degenerate anisotropic ternary quadratic form defining $Q$.
By Tsen's theorem, $q$ becomes isotropic over $C(t)=k(\sqrt{-1})$.
Let $v+\sqrt{-1}w$ be a non-zero isotropic vector, with $v,w\in k^3$.
For the polar form $B_q(v,w)=(q(v+w)-q(v)-q(w))/2$, we have
\[
 0=q(v+\sqrt{-1}w)
  =q(v)-q(w)+2\sqrt{-1}B_q(v,w).
\]
It follows that $q(v)=q(w)$ and $B_q(v,w)=0$.
Anisotropy implies that both vectors are non-zero and that their common value $a\coloneqq q(v)=q(w)$ is non-zero.
They are linearly independent, since a linear dependence together with orthogonality would force one of them to vanish.
Thus they span a non-degenerate plane on which $q$ has diagonal form $\langle a,a\rangle$.
Splitting off the orthogonal complement and dividing the equation by $a$, we obtain
\[
 x^2+y^2=g(t)z^2,\qquad g\in k^\times.
\]

Multiplying $g$ by a square in $k^\times$ does not change the isomorphism class of the conic, by rescaling $z$.
We may therefore clear denominators by multiplying by the square of a denominator and remove the square factors of the resulting polynomial.
Since $R$ is real closed, its monic irreducible polynomials have degree one or two.
Every monic irreducible quadratic has the form $(t-a)^2+b^2$ with $b\ne0$, and is the norm of $t-a+\sqrt{-1}b$ from $C(t)$ to $k$.
If such a factor divides $g$, the substitution
\[
 x'+\sqrt{-1}y'
 =\frac{x+\sqrt{-1}y}{t-a+\sqrt{-1}b}
\]
is an invertible $k$-linear transformation in $x,y$ and gives
\[
 x'^2+y'^2=\frac{g(t)}{(t-a)^2+b^2}z^2.
\]
Repeating this operation, we may assume that $g(t)=c\prod_{j=1}^{\ell}(t-a_j)$, where the $a_j$ are distinct elements of $R$ and $c\in R^\times$.

If $\ell$ is odd, translate the coordinate so that none of the roots is zero.
Writing $u=t^{-1}$, multiply the equation by $u^{\ell+1}$ and rescale $x,y$ by $u^{(\ell+1)/2}$.
The resulting polynomial on the right is $c u\prod_{j=1}^{\ell}(1-a_j u)$, which is square-free of even degree $\ell+1$.
This only changes the coordinate on the base and the presentation of the generic conic.
Renaming the coordinate, ordering the roots and absorbing the leading coefficient into $c$, we obtain the normal form \eqref{eq:conic-normal-form}.

We next construct a smooth projective model of this generic conic.
Take the two trivial projective plane bundles over the affine charts of $\PP_R^1$ with parameters $t$ and $u=t^{-1}$ and glue them on the overlap by
\[
 [x_\infty:y_\infty:z_\infty]
 =[u^m x_0:u^m y_0:z_0].
\]
The transition matrix $\operatorname{diag}(u^m,u^m,1)$ is invertible on the overlap.
Thus the resulting bundle is the projectivization $\PP_{\PP_R^1}(\mathcal E)$ of a vector bundle $\mathcal E$ of rank three on $\PP_R^1$.
Consider the closed subschemes over the two charts defined by
\begin{align*}
 x_0^2+y_0^2&=cP(t)z_0^2,\\
 x_\infty^2+y_\infty^2
 &=c\prod_{j=1}^{2m}(1-a_j u)z_\infty^2.
\end{align*}
On the overlap, after the indicated change of coordinates, the second defining equation is the first multiplied by the unit $u^{2m}$.
They therefore define the same closed subscheme on the overlap and glue to a closed subscheme $Y\subseteq\PP_{\PP_R^1}(\mathcal E)$.
In particular, $Y$ is projective over $R$.
Write $\pi:Y\to\PP_R^1$ for the induced morphism.

We check smoothness over $C$.
At any smooth point of a geometric fiber, at least one partial derivative with respect to the fiber coordinates is non-zero in a local affine chart.
The Jacobian criterion therefore implies that the total space is smooth at that point.
The only singular geometric fibers occur at $t=a_j$.
Each is the union of the two conjugate lines $x_0\pm\sqrt{-1}y_0=0$.
The unique singular point of each such fiber is $[0:0:1]$.
In the chart $z_0=1$, the derivative of the defining equation with respect to $t$ at this point is $-cP'(a_j)\ne0$, since $a_j$ is a simple root.
At infinity, the fiber has equation $x_\infty^2+y_\infty^2=cz_\infty^2$ and is smooth.
Thus $Y$ is smooth over $R$.
Over each of the two affine charts of the base, the defining quadratic polynomial is primitive over the corresponding polynomial ring, since the coefficients of the first two square terms are one.
It is irreducible over the fraction field, since it defines a smooth plane conic there.
By Gauss's lemma and unique factorization, the corresponding graded coordinate rings are integral domains, so both restrictions of $Y$ are integral.
These integral open subschemes cover $Y$ and have non-empty intersection, since both contain the generic fiber.
Thus $Y$ is integral.
Since the generic fibers of $X$ and $Y$ are isomorphic over $R(t)$ after the chosen change of base coordinate, their function fields are isomorphic over $R$.
Hence $X$ and $Y$ are $R$-birational.

We now compute the number of semialgebraically connected components of $Y(R)$.
Let $I=\pi(Y(R))\subseteq\PP^1(R)$, where $\pi$ also denotes the induced map on real points.
Over a finite value of $t$, the fiber has a real point precisely when $cP(t)\ge0$.
If $cP(t)>0$, the fiber contains the point $[\sqrt{cP(t)}:0:1]$.
If $cP(t)=0$, its only real point is $[0:0:1]$.
If $cP(t)<0$, the defining equation forces all three coordinates to vanish, so the fiber has no real point.
The equation over the other chart shows that infinity belongs to $I$ exactly when $c>0$.
Each non-empty real fiber is thus either the real locus of a smooth conic isomorphic over $R$ to $\PP^1_R$, or a singleton.
In either case it is semialgebraically connected.
For $\PP^1(R)$, this follows from the fact that its two standard affine charts are semialgebraically connected and have non-empty intersection.
The map $Y(R)\to I$ is a continuous semialgebraic surjection that takes closed semialgebraic subsets to closed subsets, by projectivity and semialgebraic compactness.
Lemma~\ref{lem:connected-fibers} therefore gives
\[
 b_0^{\mathrm{sa}}(Y(R))=b_0^{\mathrm{sa}}(I).
\]

Suppose first that $m>0$.
Removing the $2m$ roots from $\PP^1(R)$ leaves $2m$ semialgebraically connected open arcs.
Indeed, after moving one root to infinity, the remaining $2m-1$ points divide the affine line into $2m$ intervals, including the two unbounded ones.
The signs of the coefficient of $z^2$ on successive arcs alternate, since the roots are simple.
The sign is well defined across the two charts, as their polynomials differ by the positive factor $u^{2m}$ on the overlap.
The sign at infinity is that of $c$.
Thus exactly $m$ arcs have positive sign.
The closure of each positive arc is semialgebraically connected and contains its two endpoints.
Each root is an endpoint of precisely one positive arc, so these closures are pairwise disjoint and exhaust $I$.
They are closed in $I$, and each is also open in $I$, since its complement is a finite union of the other closures.
Hence they are precisely the semialgebraically connected components of $I$.
If $m=0$, the equation is constant on the base, and $I$ is the whole projective line or empty according as $c>0$ or $c<0$.

The preceding calculation of $b_0^{\mathrm{sa}}(I)$ therefore gives the right-hand side of \eqref{eq:conic-component-count} for $b_0^{\mathrm{sa}}(Y(R))$.
Since $X$ and $Y$ are smooth projective varieties and are $R$-birational, Lemma~\ref{lem:birational} gives
\[
 b_0^{\mathrm{sa}}(X(R))=b_0^{\mathrm{sa}}(Y(R)),
\]
which proves \eqref{eq:conic-component-count}.
\end{proof}

When $m>0$, the number of semialgebraically connected components is therefore half the number of geometric singular fibers of the model $Y$ constructed in the proof.
These need not be the singular fibers of the original conic fibration.

The component count restricts the possible normal forms when the real locus is non-empty and semialgebraically connected.
This yields the rationality criterion.

\begin{corollary}[{\cite[Corollary 6.17(b)]{CTPS26}}]
\label{cor:conic-rational}
Let $X$ be a smooth projective surface over $R$ admitting a conic fibration over $\PP_R^1$.
If $X(R)$ is non-empty and semialgebraically connected, then $X$ is $R$-rational.
\end{corollary}

\begin{proof}
Choose a normal form as in Proposition~\ref{prop:conic-components}.
Since $b_0^{\mathrm{sa}}(X(R))=1$, formula \eqref{eq:conic-component-count} shows that either $m=0$ and $c>0$, or $m=1$.

In the first case, $[\sqrt c:0:1]$ is an $R(t)$-point of the generic conic.
Hence the conic is isomorphic to $\PP^1_{R(t)}$ and $R(X)\simeq_R R(t,s)$, with $s$ transcendental over $R(t)$.
Thus $X$ is $R$-rational.

In the second case, the affine chart $z=1$ of the generic conic shows that the function field of $X$ is the function field of the affine surface
\[
 x^2+y^2=c(t-a_1)(t-a_2).
\]
This surface is also the chart $W=1$ of the quadric
\[
 Q':\quad X_1^2+X_2^2=c(T-a_1W)(T-a_2W)
 \subseteq\PP_R^3.
\]
Setting $U=T-a_1W$ and $V=T-a_2W$ gives an invertible linear change of coordinates, since $a_1\ne a_2$.
The quadric becomes
\[
 X_1^2+X_2^2=cUV.
\]
Since $c\ne0$, this is a smooth quadric surface.
On the affine chart $U=1$, the coordinate $V$ is determined by
\[
 V=\frac{X_1^2+X_2^2}{c},
\]
so the chart is isomorphic to $\mathbb A_R^2$.
Consequently $Q'$, and hence $X$, is $R$-rational.
\end{proof}

\section{Proof of the rationality criterion}
\label{sec:conclusion}
We use Iskovskikh's classification of minimal geometrically rational surfaces over arbitrary fields \cite[Theorem 1]{Isk80}, in the form stated in \cite[Theorem 2.4]{CTKM08}.

Over $R$, every smooth projective geometrically rational surface admits a birational morphism to a smooth projective minimal surface.
Indeed, each non-trivial birational contraction to a smooth projective surface decreases the Picard number, which is a positive integer.
Here a smooth projective surface is called minimal over $R$ if every birational morphism from it to a smooth projective surface over $R$ is an isomorphism.

By the classification, such a minimal model is either a surface of Picard number two admitting a conic bundle structure over a smooth conic, or a del Pezzo surface of Picard number one.

The rank of the Picard group used in the cited classification agrees with the numerical Picard number for geometrically rational surfaces.
Indeed, linear and numerical equivalence agree over $C$.
The natural pullback map
\[
 \Pic(F)\longrightarrow\Pic(F_C)^G
\]
is injective by the Hochschild--Serre exact sequence, since $H^1(G,C^\times)=0$.
Its cokernel is annihilated by two by the norm construction.
Consequently,
\[
 \operatorname{rank}_{\mathbb Z}\Pic(F)
 =\dim_{\mathbb R}N^1(F_C)^G
 =\rho(F).
\]

It remains to determine the possible degrees of the del Pezzo surfaces of Picard number one and to treat the degrees not covered by Section~\ref{sec:low-degree}.

\begin{lemma}
\label{lem:high-degree}
Let $F$ be a smooth del Pezzo surface over $R$ with $\rho(F)=1$.
Then its degree belongs to $\{1,2,8,9\}$.
If its degree is nine, then $F\simeq\PP_R^2$.
If its degree is eight and $F(R)\ne\varnothing$, then $F$ is $R$-rational.
\end{lemma}

\begin{proof}
The geometric classification gives $1\le d=K_F^2\le9$.
If $d\leq7$, it also gives a geometric exceptional curve $E$.
Since $\rho(F)=1$, the invariant numerical class of $E+\overline E$ is a multiple of $-K_{F_C}$.
Its intersection with $-K_{F_C}$ is two, so that multiple is $2/d$.
Taking self-intersections gives
\[
 -2+2E\cdot\overline E=\frac{4}{d}.
\]
The intersection $E\cdot\overline E$ is an integer even if the curves coincide, so $2/d$ is an integer.
This gives $d=1$ or $2$.

If $d=9$, then $F_C\simeq\PP_C^2$, so $F$ is a Severi--Brauer surface.
As observed in the proof of Corollary~\ref{cor:twist}, every Severi--Brauer surface over $R$ is split.
Hence $F\simeq\PP_R^2$ even without assuming the existence of an $R$-point.

Suppose now that $d=8$ and $F(R)\ne\varnothing$.
The geometric surface is either the blow-up of $\PP_C^2$ at one point or $\PP_C^1\times\PP_C^1$.
In the first case the unique exceptional curve is necessarily invariant.
Its numerical class would be a multiple of $-K_{F_C}$ and would have non-negative self-intersection, contradicting its self-intersection $-1$.
In the second case, conjugation either preserves both rulings or exchanges them.
Since $\rho(F)=1$, it must exchange the two rulings.
In particular, the class of $\mathcal O(1,1)$ is invariant.

The existence of an $R$-point implies that pullback induces an isomorphism $\Pic(F)\simeq\Pic(F_C)^G$.
Indeed, the Hochschild--Serre exact sequence gives
\[
 0\longrightarrow\Pic(F)\longrightarrow\Pic(F_C)^G
 \longrightarrow\Br(R)\longrightarrow\Br(F),
\]
and the last map is injective because evaluation at an $R$-point is a left inverse.
Thus the class of $\mathcal O(1,1)$ descends to a line bundle $L$ on $F$.
By base change for global sections, $\dim_R H^0(F,L)=4$.
The evaluation map for $L$ is surjective after extension to $C$, hence is surjective over $R$.
The morphism defined by the complete linear system of $L$ becomes the Segre embedding after base change to $C$.
It is therefore a closed immersion over $R$.
Its image is a smooth quadric in $\PP_R^3$, since its degree is two after base change.
It has an $R$-point by hypothesis, so it is $R$-rational by projection from that point.
\end{proof}

We can now combine the classification with the results of Sections~\ref{sec:low-degree} and \ref{sec:structure} to establish the criterion.

\begin{theorem}
\label{thm:main}
\MainCriterionStatement
\end{theorem}

\begin{proof}
Suppose first that $F$ is $R$-rational.
By Lemma~\ref{lem:birational},
\[
 b_0^{\mathrm{sa}}(F(R))=b_0^{\mathrm{sa}}(\PP^2(R))=1.
\]
The last equality follows from the standard affine cover of $\PP^2(R)$, since each chart is semialgebraically connected and all three contain $[1:1:1]$.
Thus $F(R)$ is non-empty and semialgebraically connected.

Conversely, suppose that $F(R)$ is non-empty and semialgebraically connected.
Take a smooth projective minimal model $F^*$ of $F$ over $R$.
Lemma~\ref{lem:birational} gives $b_0^{\mathrm{sa}}(F^*(R))=b_0^{\mathrm{sa}}(F(R))=1$, so $F^*(R)$ is non-empty and semialgebraically connected.

If $F^*$ is a conic bundle $f:F^*\to B$, then the image of any real point under $f$ gives a real point of the smooth conic $B$.
Hence $B\simeq\PP^1_R$.
The generic fiber is a smooth conic, so Corollary~\ref{cor:conic-rational} shows that $F^*$ is $R$-rational.

Otherwise $F^*$ is a del Pezzo surface of Picard number one.
By Lemma~\ref{lem:high-degree} its degree is one, two, eight or nine.
In degree one Theorem~\ref{thm:low-degree-components} gives five semialgebraically connected components of $F^*(R)$, and in degree two it gives four, both contradicting the assumption that the real locus has only one component.
In degrees eight and nine Lemma~\ref{lem:high-degree} proves rationality.
In every possible case, $F^*$ is $R$-rational.
Since $F$ is $R$-birational to $F^*$, it is also $R$-rational.
\end{proof}

The criterion can now be related to stable rationality and the Galois cohomology of the geometric Picard group using the results of Colliot-Th\'el\`ene.

\begin{corollary}
\label{cor:stable}
Let $F$ be a smooth projective geometrically rational surface over a real closed field $R$.
With $C=R(\sqrt{-1})$ and $G=\Gal(C/R)$, the following conditions are equivalent.
\begin{enumerate}[label=\textup{(\roman*)}]
\item $F$ is $R$-rational.
\item $F$ is stably $R$-rational.
\item $F(R)$ is non-empty and semialgebraically connected.
\item $F(R)$ is non-empty and $H^1(G,\Pic(F_C))=0$.
\end{enumerate}
\end{corollary}

\begin{proof}
The equivalence (i)$\Leftrightarrow$(iii) is Theorem~\ref{thm:main}, and (i)$\Rightarrow$(ii) is immediate.
For (ii)$\Rightarrow$(iv), some product $F\times_R\PP^m_R$ is $R$-birational to a projective space.
Since $R$ is infinite, every non-empty open subset of a projective space over $R$ has an $R$-point.
It follows that $F\times_R\PP^m_R$, and hence $F$, has an $R$-point.
The vanishing of $H^1(G,\Pic(F_C))$ follows from \cite[Theorem 1.1]{CT19}.

For (iv)$\Rightarrow$(i), apply \cite[Theorem 1.2]{CT19}.
The surface $F$ is split by the finite cyclic extension $C/R$ in the sense of that theorem.
Indeed, $F(C)\ne\varnothing$ and $C$ is already an algebraic closure of $R$, so $\Pic(F_C)$ is the geometric Picard group.
If $F$ were not $R$-rational, that theorem would give a finite separable extension $R'/R$ such that $H^1(R',\Pic(F_C))\ne0$, where the cohomology is taken with respect to the absolute Galois group of $R'$.
But the only possibilities, up to $R$-isomorphism, are $R$ and $C$.
The group is zero for $R'=C$, since $C$ is algebraically closed, and for $R'=R$ by (iv).
This proves (i).
\end{proof}

The equivalence of conditions \textup{(i)}, \textup{(ii)} and \textup{(iv)} in Corollary~\ref{cor:stable} follows from Colliot-Th\'el\`ene's results without using Theorem~\ref{thm:main}.
We will use this equivalence in Section~\ref{sec:spec-foundations} to give another proof of the rationality criterion.

\begin{remark}
There is also a semialgebraic proof of \textup{(ii)}$\Rightarrow$\textup{(iii)} in Corollary~\ref{cor:stable}.
If $F$ is stably $R$-rational, then $F\times_R\PP_R^m$ is $R$-birational to $\PP_R^{m+2}$ for some $m\geq0$.
By Lemma~\ref{lem:birational}, $F(R)\times\PP^m(R)$ is non-empty and semialgebraically connected.
Since its projection to $F(R)$ is a continuous semialgebraic surjection, the same holds for $F(R)$.
This implication holds for smooth projective varieties of every dimension.
Its converse fails for certain geometrically rational threefolds over the field of real Puiseux series \cite[Theorem 3.12]{CTPS26}.
Thus replacing rationality by stable rationality does not extend the criterion of Theorem~\ref{thm:main} to all geometrically rational varieties of higher dimension.
\end{remark}

\section{Simultaneous specialization and its applications}
\label{sec:spec-foundations}

\subsection{The geometric Picard lattice and descent of line bundles}
Recall that $R_0$ is the field of real algebraic numbers and $C_0=R_0(\sqrt{-1})$.
For a smooth projective geometrically rational surface $F$ over $R$ we write
\[
 \mathcal P(F)=(\Pic(F_C),\cdot,K_{F_C},\sigma).
\]
The involutions over $R$ and $R_0$ correspond under restriction of automorphisms from $C$ to $C_0$.
The Hochschild--Serre exact sequence \cite[Section 4.3]{CTS21} gives
\begin{equation}\label{eq:picard-descent}
 0\longrightarrow\Pic(F)\longrightarrow\Pic(F_C)^G
 \xrightarrow{\delta_F}\Br(R)\longrightarrow\Br(F).
\end{equation}
Thus the image of $\Pic(F)$ consists of the invariant classes with zero descent obstruction.
If $F$ has an $R$-point, evaluation at that point shows that $\delta_F=0$.
We will retain the obstruction in the comparison even when there is no real point.

\begin{theorem}
\label{thm:specialization}
\SpecializationStatement
\end{theorem}

\begin{proof}
We first record a finite collection of geometric data on $F_C$.
After spreading out these data, we choose a parameter that also preserves the semialgebraic homeomorphism type of the real locus.

\smallskip\noindent
\emph{Step 1. The geometric data and the obstruction to descent.}
Since $F_C$ is rational, the factorization theorem for birational maps of smooth projective surfaces gives a common resolution
\[
 F_C\xleftarrow{p}Y\xrightarrow{q}\PP_C^2
\]
in which $p$ and $q$ are compositions of $n$ and $m$ point blow-ups, respectively.
The formula for the Picard group of a blow-up at a point shows that $\Pic(Y)$ is free of rank $m+1$ and that $\Pic(F_C)$ is free of rank $r=m+1-n$.
Choose line bundles $L_1,\ldots,L_r$ whose classes form an integral basis of $\Pic(F_C)$.
With $h=q^*[\mathcal O_{\PP_C^2}(1)]$, write $e_1,\ldots,e_m$ and $f_1,\ldots,f_n$ for the classes of the total transforms of the exceptional divisors of the sequences defining $q$ and $p$, respectively.
The two ordered bases of $\Pic(Y)$ are
\[
 (h,e_1,\ldots,e_m),\qquad
 (p^*[L_1],\ldots,p^*[L_r],f_1,\ldots,f_n).
\]
In the first basis the intersection matrix is $J=\operatorname{diag}(1,-1,\ldots,-1)$.
Let $U\in\operatorname{GL}_{m+1}(\mathbb Z)$ be the matrix whose columns are the coordinates of the second basis in the first.
The intersection matrix in the second basis is $U^{\mathsf T}JU$.

Record isomorphisms of line bundles realizing each column of $U$, as well as isomorphisms
\[
 \sigma^*L_j\simeq\bigotimes_{i=1}^r L_i^{\otimes a_{ij}},\qquad
 \omega_{F_C}\simeq\bigotimes_{i=1}^r L_i^{\otimes k_i},
\]
where $a_{ij}$ and $k_i$ describe the action of conjugation and the canonical class in the chosen basis.
The common resolution itself need not carry a compatible Galois action.

We next describe $\delta_F$ explicitly.
If $[N]\in\Pic(F_C)^G$, choose an isomorphism $u\colon\sigma^*N\to N$.
Since $F_C$ is projective and integral, we have
\[
 u\circ\sigma^*u=c\,\operatorname{id}_N
 \qquad\text{for some }c\in C^\times.
\]
Conjugating this identity and composing with $u$ gives $\overline c=c$.
Replacing $u$ by $\lambda u$ multiplies $c$ by $\lambda\overline\lambda$.
Under the identification
\[
 \Br(R)=H^2(G,C^\times)\simeq R^\times/N_{C/R}(C^\times)
 \xrightarrow[\sim]{\operatorname{sgn}}\{1,-1\},
\]
the obstruction $\delta_F([N])$ is represented by the sign of $c$.
Indeed, the descent condition is $u\circ\sigma^*u=\operatorname{id}_N$, and a rescaling achieves this exactly when $c$ is positive.
This determines the obstruction since $\Br(R)$ has order two.

Choose an integral basis of $\Pic(F_C)^G$ and represent its elements by line bundles $N_1,\ldots,N_\ell$, each a tensor product of integral powers of the $L_i$.
For each $j$ choose $u_j$ as above and rescale it so that
\begin{equation}\label{eq:descent-signs}
 u_j\colon\sigma^*N_j\xrightarrow{\sim}N_j,\qquad
 u_j\circ\sigma^*u_j=\varepsilon_j\operatorname{id}_{N_j},
 \qquad \varepsilon_j\in\{1,-1\}.
\end{equation}
By \eqref{eq:picard-descent}, an invariant class $\sum_j m_j[N_j]$ descends to $F$ exactly when $\prod_j\varepsilon_j^{m_j}=1$.

\smallskip\noindent
\emph{Step 2. Spreading out and preservation of the Picard groups.}
The field $C$ is the filtered union of the rings $A[\sqrt{-1}]$, where $A$ ranges over the finitely generated $\mathbb Q$-subalgebras of $R$.
Choose such an algebra $A$ and put $S=\Spec A$ and $S'=\Spec A[\sqrt{-1}]$.
Using a projective embedding of $F$, we descend it to a projective family $\mathcal F\to S$ whose fiber along the inclusion $A\hookrightarrow R$ is $F$.
The algebra $A$ may be enlarged and localized so that $\mathcal F\to S$ is smooth of relative dimension two.
If $F$ is del Pezzo, we also arrange that the relative anticanonical bundle is relatively ample.
These conditions hold at the original fiber and can be imposed by the usual limit and openness results.

By the limit results of \cite[Tag 01ZL]{Stacks}, we may enlarge $A$ so that the data of Step~1 spread out over $S'$.
This includes the chosen isomorphisms of line bundles and the identities they satisfy.
Any finite collection of coefficients in $C$ lies in $A[\sqrt{-1}]$ once we include its real and imaginary parts in $A$.
To invert a non-zero element $b$ of $A[\sqrt{-1}]$ we may invert $b\overline b$ in $A$.
Thus conjugation continues to act on $S'$ and on $\mathcal F_{S'}$.
Denote this involution by $\tau$.

Each blow-up center descends to a section of the corresponding smooth relative surface over $S'$.
We construct the two sequences by successively blowing up these sections.
Near the image of a section we can choose \'etale coordinates in which its ideal is pulled back from that of the zero section in $\mathbb A^2_{S'}$.
The blow-up of this zero section is covered by two affine planes over $S'$, and the standard charts and their transition maps commute with arbitrary base change.
Since blow-ups commute with \'etale base change and are isomorphisms away from their centers, each relative surface is smooth and each geometric fiber is obtained by the indicated point blow-ups.
Spreading out the identification of the final surfaces, together with its inverse, gives
\[
 \mathcal F_{S'}\xleftarrow{p}\mathcal Y\xrightarrow{q}\PP^2_{S'}.
\]
The same local description shows that the line bundle associated with each relative exceptional divisor restricts on every geometric fiber to the line bundle associated with the exceptional divisor of the corresponding point blow-up.
By functoriality of pullback, the analogous statement holds for their total transforms on $\mathcal Y$.

Write $\mathcal L_i$ for the line bundles on $\mathcal F_{S'}$ extending the $L_i$ and form $\mathcal N_j$ from them using the same tensor powers as for $N_j$.
In particular, the isomorphisms encoding $U$, the Galois action and the canonical class extend over $S'$.
The isomorphisms $u_j$ extend to isomorphisms $\tau^*\mathcal N_j\to\mathcal N_j$ satisfying \eqref{eq:descent-signs} with $\tau$ in place of $\sigma$.

Let $s\colon\Spec\Omega\to S'$ be a geometric point, where $\Omega$ is algebraically closed.
A subscript $s$ denotes base change along this point or its composite with $S'\to S$.
Write $L_{i,s}$ for the restriction of $\mathcal L_i$ to $\mathcal F_s$ and $f_{j,s}$ for the classes of the total transforms of the corresponding exceptional divisors of $p_s$.
The common resolution on this fiber is integral, since it is obtained from $\PP^2_\Omega$ by successive blow-ups at points.
The blow-up morphisms are surjective, so $\mathcal F_s$ is irreducible.
It is also smooth over $\Omega$ and hence integral.
The two sequences exhibit $\mathcal F_s$ as a rational surface.
This applies to every geometric fiber of $\mathcal F$, since each geometric point of $S$ lifts to $S'$.

On this fiber, the classes corresponding to $(h,e_1,\ldots,e_m)$ form an integral basis of $\Pic(\mathcal Y_s)$ with intersection matrix $J$.
The recorded isomorphisms give the same matrix $U$ on this fiber.
Since $U$ is unimodular, the classes
\[
 p_s^*[L_{1,s}],\ldots,
 p_s^*[L_{r,s}],
 f_{1,s},\ldots,f_{n,s}
\]
form another integral basis of $\Pic(\mathcal Y_s)$.

The formula for the Picard group of a blow-up at a point gives an orthogonal direct sum decomposition
\[
 \Pic(\mathcal Y_s)
 =
 p_s^*\Pic(\mathcal F_s)
 \perp
 \bigoplus_{j=1}^n\mathbb Zf_{j,s}.
\]
It follows that the classes of $L_{1,s},\ldots, L_{r,s}$ form an integral basis of $\Pic(\mathcal F_s)$.
Since pullback along $p_s$ preserves intersection numbers, the intersection matrix in this basis is the upper left $r\times r$ block of $U^{\mathsf T}JU$.
This proves that the intersection form is preserved on every geometric fiber.

Now let $K$ be a real closed field, put $C_K=K(\sqrt{-1})$ and take $t\in S(K)$.
The homomorphism $A\to K$ extends to a homomorphism $A[\sqrt{-1}]\to C_K$ compatible with conjugation.
It defines a geometric point $s_t\colon\Spec C_K\to S'$ over $t$.
Writing $\sigma_K$ for conjugation on $C_K$, we have $\tau\circ s_t=s_t\circ\Spec(\sigma_K)$.
In particular, $(\tau^*\mathcal L_i)_{s_t}$ is the conjugate of $L_{i,s_t}$.
The matrix of conjugation in the specialized basis is therefore $(a_{ij})$.
The canonical class has the same coordinates $k_i$, since the relative canonical bundle of a smooth family commutes with base change.
We obtain an isomorphism $\mathcal P(F)\simeq\mathcal P(\mathcal F_t)$.

Since the matrix of conjugation is unchanged, the restrictions of the $\mathcal N_j$ to $\mathcal F_{s_t}$ represent an integral basis of the invariant lattice.
The identities \eqref{eq:descent-signs} specialize with the same signs.
Consequently, the isomorphism preserves the descent obstruction under the sign identifications of $\Br(R)$ and $\Br(K)$.
It therefore carries the image of $\Pic(F)$ onto the image of $\Pic(\mathcal F_t)$.
In the del Pezzo case, relative ampleness and preservation of the canonical class and its square give the required degree.

\smallskip\noindent
\emph{Step 3. Preservation of the real locus.}
Since $A$ is finitely generated over $\mathbb Q$, we may realize $S$ as a closed subscheme of an affine space over $\mathbb Q$.
Using the projective embedding of $\mathcal F$ as in Corollary~\ref{lem:definable-projective}, we obtain a semialgebraic family over $S(R_0)$.
By \cite[Theorem 6.4]{DK82} there is a finite semialgebraic partition of $S(R_0)$ over which this family is trivial, including a part with empty fibers if necessary.
The partition and the trivializations extend to $R$ as in the proof of Proposition~\ref{thm:definable-components}.

Let $t_R\in S(R)$ be the parameter defined by $A\hookrightarrow R$ and let $T$ be the part with $t_R\in T(R)$.
Since the extension $R/R_0$ is elementary, there is a point $t_0\in T(R_0)$.
Set $F_0=\mathcal F_{t_0}$.
The two fibers of the trivialization over $T(R)$ give $F(R)\sahomeo(F_0)_R(R)$.
Applying Step~2 with $K=R_0$ and $t=t_0$ gives the desired isomorphism $\Phi$ and the asserted compatibility with descent.
\end{proof}

Theorem~\ref{thm:specialization} compares the indicated invariants without asserting that $F$ itself descends to $R_0$.
The following example explains why we keep track of the subgroup of classes defined over the ground field.

\begin{example}
\label{ex:descent}
Let $Q$ be a smooth conic over $R$ with $Q(R)=\varnothing$.
Put $X=Q\times_R\PP^1_R$ and $Y=Q\times_R Q$.
Both real loci are empty, and $\mathcal P(X)\simeq\mathcal P(Y)$.
Indeed, in each case the pullbacks of the classes of degree one from the two geometric factors form a basis in which
\[
 \Pic(X_C)\simeq\Pic(Y_C)\simeq\mathbb Z^2,\quad
 (a,b)^2=2ab,\quad K=(-2,-2),\quad \sigma=1.
\]
The class of degree one on $Q_C$ does not descend.
Otherwise the descended line bundle would have a non-zero section by base change and hence an effective divisor of degree one on $Q$, contradicting $Q(R)=\varnothing$.
Its obstruction is the unique non-zero element of $\Br(R)$.
By functoriality of \eqref{eq:picard-descent} for the projections, the images of $\Pic(X)$ and $\Pic(Y)$ in $\mathbb Z^2$ are respectively
\[
 \{(a,b)\in\mathbb Z^2\mid a\equiv0\pmod 2\}
 \quad\text{and}\quad
 \{(a,b)\in\mathbb Z^2\mid a+b\equiv0\pmod 2\}.
\]
The first contains the primitive isotropic vector $(0,1)$ of the ambient lattice.
In the second, every isotropic vector is divisible by two in the ambient lattice.
Thus no isometry of the geometric lattices identifies these two subgroups.
\end{example}

\subsection{Real comparison and the Picard number}
We can now compare a surface over $R$ with a surface over $\mathbb R$ by extending scalars from $R_0$.

\begin{corollary}
\label{cor:realcomparison}
Let $F$ be a smooth projective geometrically rational surface over $R$.
There exist a smooth projective geometrically rational surface $F'$ over $\mathbb R$ and an isomorphism $\mathcal P(F')\simeq\mathcal P(F)$ identifying the images of $\Pic(F')$ and $\Pic(F)$ in the geometric Picard groups.
Moreover,
\[
 \dim_{\Ftwo}H^i(F'(\mathbb R),\Ftwo)
 =\dim_{\Ftwo}H^i_{\mathrm{sa}}(F(R),\Ftwo)
 \quad\text{for all }i\geq0.
\]
If $F$ is del Pezzo, $F'$ can be chosen del Pezzo of the same degree.
\end{corollary}

\begin{proof}
Take $F'=(F_0)_{\mathbb R}$ for $F_0$ as in Theorem~\ref{thm:specialization}.
Apply Step~2 of the proof with $K=\mathbb R$ to the point induced by $t_0$.
It gives the required isomorphism and its compatibility with the subgroups of classes that descend.
On the real side, $F(R)\sahomeo(F_0)_R(R)$ by Theorem~\ref{thm:specialization}.
Since $F_0$ is projective over $R_0$, \cite[Corollary 4.4]{DK82} gives
\[
 H^i_{\mathrm{sa}}((F_0)_R(R),\Ftwo)
 \simeq H^i(F'(\mathbb R),\Ftwo).
\]
The asserted equality of Betti numbers follows.
\end{proof}

\begin{corollary}
\label{cor:sa-euler-rank}
Let $F$ be a smooth projective geometrically rational surface over $R$.
Then
\begin{equation}\label{eq:sa-euler-rank}
 2\rho(F)=12-K_F^2-\sachi(F(R)).
\end{equation}
In particular, if $F(R)=\varnothing$, then $K_F^2$ is even and $\rho(F)=6-K_F^2/2$.
\end{corollary}

\begin{proof}
Choose $F'$ as in Corollary~\ref{cor:realcomparison}.
The isomorphism of lattices preserves the square of the canonical class and the dimension of the invariant subspace over $\mathbb Q$, so $K_{F'}^2=K_F^2$ and $\rho(F')=\rho(F)$.
Since $F'(\mathbb R)$ admits a finite triangulation, its Euler characteristic is independent of the coefficient field.
The comparison of Betti numbers gives $\chi(F'(\mathbb R))=\sachi(F(R))$.
Now apply \eqref{eq:real-euler-rank} to $F'$.
\end{proof}

For example, $u^2=-(x_0^4+x_1^4+x_2^4)$ defines a del Pezzo surface of degree two since the branch quartic is smooth.
Its real locus is empty, so its Picard number is five.

\begin{corollary}
\label{cor:family-rank}
Let $f:\mathcal X\to S$ be a smooth projective morphism over a scheme $S$ of finite type over $\mathbb Q$.
Assume that all geometric fibers are rational surfaces.
For every integer $r$, the condition $\rho(\mathcal X_t)=r$ on $t\in S(R)$ is uniformly first-order definable over $\mathbb Q$ as $R$ ranges over real closed fields.
\end{corollary}

\begin{proof}
The self-intersection of the canonical class is locally constant on $S$.
Indeed, on each geometric fiber $X$, Riemann--Roch and rationality give
\[
 \chi(X,\omega_X^{-1})=\chi(X,\mathcal O_X)+K_X^2=1+K_X^2.
\]
Since $f$ is smooth, the relative anticanonical bundle is flat over $S$.
As $f$ is projective, the Euler characteristic of this flat family of sheaves is locally constant.
Choose a finite affine open cover of $S$ on each member of which $K^2$ is constant, say equal to $d$.
On such an open set, \eqref{eq:sa-euler-rank} gives
\[
 \rho(\mathcal X_t)=r
 \quad\Longleftrightarrow\quad
 \sachi(\mathcal X_t(R))=12-d-2r.
\]
The right side is uniformly first-order definable by the observation following Corollary~\ref{lem:definable-projective}.
The finitely many formulas on these charts give the assertion.
\end{proof}

In particular, this applies to del Pezzo surfaces of every degree, including degrees eight and nine.
For degrees one and two, the formulas of Section~\ref{sec:low-degree} additionally describe how conjugation acts on the pairs of curves above contact sections when the Picard number is one.

\subsection{Picard cohomology and rationality}
We now use Theorem~\ref{thm:specialization} to extend Silhol's formulas for the Galois cohomology of the geometric Picard group to arbitrary real closed fields.

\begin{theorem}
\label{thm:silhol}
Let $F$ be a smooth projective geometrically rational surface over $R$ with $F(R)\ne\varnothing$.
Set $s=b_0^{\mathrm{sa}}(F(R))$ and $b_1=\dim_{\Ftwo}H^1_{\mathrm{sa}}(F(R),\Ftwo)$.
Then
\begin{align*}
 H^1(G,\Pic(F_C))&\simeq(\mathbb Z/2)^{2s-2},\\
 H^2(G,\Pic(F_C))&\simeq(\mathbb Z/2)^{b_1}.
\end{align*}
Here $H^i(G,\Pic(F_C))$ denotes group cohomology for the natural Galois action on $\Pic(F_C)$.
\end{theorem}

\begin{proof}
Set $M=\Pic(F_C)$.
Since $G$ has order two, the standard formulas for cyclic group cohomology give
\[
 H^1(G,M)=\frac{\ker(1+\sigma)}{(1-\sigma)M},\qquad
 H^2(G,M)=\frac{M^G}{(1+\sigma)M}.
\]
Both groups are finite and annihilated by two.
It therefore suffices to compute their dimensions over $\Ftwo$.

By Corollary~\ref{cor:realcomparison}, we may compute both group cohomology dimensions on a corresponding surface $F'$ over $\mathbb R$, whose real locus is non-empty and has the same Betti numbers.
We identify $G$ with $\Gal(\mathbb C/\mathbb R)$.

The first formula is Silhol's theorem \cite[Theorem 4]{Sil87}.
For the second formula set $N=H^2(F'(\mathbb C),\mathbb Z)$ and write $\sigma_N$ for the action of conjugation on $N$.
As in the proof of \eqref{eq:real-euler-rank}, the first Chern class identifies $\Pic(F'_{\mathbb C})$ with $N(1)$.
Conjugation on the twist acts as $-\sigma_N$, so
\[
 H^2(G,M)\simeq
 \frac{\ker(1+\sigma_N)}{(1-\sigma_N)N}
 = H^1(G,N).
\]
By \cite[Section III.3, Proposition 1]{Sil87}, this last group is isomorphic to $H^1(F'(\mathbb R),\Ftwo)$.
Corollary~\ref{cor:realcomparison} gives the asserted dimension.
\end{proof}

\begin{remark}
\label{rem:equivariant-cohomology}
The formulas of Theorem~\ref{thm:silhol} can also be deduced from equivariant semialgebraic cohomology \cite[Sections 1.1, 1.2.2 and 1.6.1]{BW20}.
Keep the notation $s,b_1$ of the theorem and set $M=\Pic(F_C)$.
Write $H_G^i$ for equivariant semialgebraic cohomology and consider the spectral sequence
\[
 E_2^{p,q}
 =
 H^p(G,H^q_{\mathrm{sa}}(F(C),\mathbb Z(1)))
 \Longrightarrow
 H_G^{p+q}(F(C),\mathbb Z(1)).
\]
We compute the ordinary semialgebraic cohomology of $F(C)$ on a common resolution of $F_C$ and $\PP_C^2$.
A blow-up at a point adds one copy of $\mathbb Z$ in degree two, generated by the exceptional divisor class, and leaves the other cohomology groups unchanged.
Indeed, the map of pairs obtained by collapsing the exceptional $\PP^1(C)$ to the center induces an isomorphism on relative cohomology by semialgebraic triangulation, and the exceptional class restricts to a generator up to sign.
The same blow-up decomposition holds for the Picard group and is compatible with the cycle class map.
For $\PP_C^2$ the odd cohomology vanishes and the hyperplane class generates the second cohomology.
Applying the two decompositions along both sides of the resolution gives vanishing in odd degrees and an isomorphism
\[
 \Pic(F_C)\xrightarrow{\sim}H^2_{\mathrm{sa}}(F(C),\mathbb Z(1)).
\]
This isomorphism is $G$-equivariant by functoriality of the twisted cycle class under conjugation, even though the resolution need not be equivariant.
Conjugation preserves the orientation in complex dimension two.
The coefficient modules in rows $q=0,2,4$ are thus $\mathbb Z(1)$, $M$ and $\mathbb Z(1)$, respectively.

Choose a point $x\in F(R)$.
Pullback along $x$ splits the pullback from the base, so all classes in the bottom row are permanent cycles.
The equivariant cycle class of $x$ in $H_G^4(F(C),\mathbb Z(2))$ maps to a generator of $H^4_{\mathrm{sa}}(F(C),\mathbb Z(2))$.
Taking products with the pullbacks of classes in $H^p(G,\mathbb Z(-1))$ shows that all classes in the top row of the spectral sequence with coefficients in $\mathbb Z(1)$ are permanent cycles as well.
Here we use the equivariant Gysin map and the projection formula of \cite[Formulas (1.22) and (1.23)]{BW20}.
Since every possible non-zero differential either enters the bottom row or leaves the top row, the spectral sequence degenerates at $E_2$.

In total degree five the outer rows each contribute a group of order two, and in total degree six they both vanish.
Thus periodicity gives
\begin{align*}
 |H_G^5(F(C),\mathbb Z(1))|
 &=2^{2+\dim_{\Ftwo}H^1(G,M)},\\
 |H_G^6(F(C),\mathbb Z(1))|
 &=2^{\dim_{\Ftwo}H^2(G,M)}.
\end{align*}
Since both degrees exceed $2\dim F=4$, restriction to $F(R)$ is an isomorphism by \cite[Section 1.1.3]{BW20}.
For the twist $\mathbb Z(1)$, formula (1.31) of that reference selects the even cohomology of $F(R)$ in degree five and the odd cohomology in degree six, with $\Ftwo$ coefficients.
By Poincar\'e duality $b_2^{\mathrm{sa}}(F(R))=s$, so
\[
 |H_G^5(F(R),\mathbb Z(1))|=2^{2s},
 \qquad
 |H_G^6(F(R),\mathbb Z(1))|=2^{b_1}.
\]
Comparing these orders yields the two formulas of Theorem~\ref{thm:silhol}.
\end{remark}

The first formula of Theorem~\ref{thm:silhol} gives a proof of the criterion without a case distinction between conic fibrations and del Pezzo surfaces.

\begin{proof}[Alternative proof of Theorem~\ref{thm:main}]
As established in the proof of Corollary~\ref{cor:stable}, the results of Colliot-Th\'el\`ene \cite[Theorems 1.1 and 1.2]{CT19} give
\[
 F\text{ is }R\text{-rational}
 \quad\Longleftrightarrow\quad
 F(R)\ne\varnothing
 \text{ and }
 H^1(G,\Pic(F_C))=0.
\]
This equivalence is independent of Theorem~\ref{thm:main}.

If $F(R)=\varnothing$, neither condition of Theorem~\ref{thm:main} holds.
Otherwise, Theorem~\ref{thm:silhol} gives
\[
 H^1(G,\Pic(F_C))=0
 \quad\Longleftrightarrow\quad
 b_0^{\mathrm{sa}}(F(R))=1.
\]
This proves the required equivalence.
\end{proof}

\subsection{The Brauer group}
Recall that $\Br(F)=H^2_{\mathrm{\acute et}}(F,\mathbb G_m)_{\mathrm{tors}}$ and $\Br_0(F)$ is the image of the structural map $\Br(R)\to\Br(F)$.
By \eqref{eq:picard-descent}, the latter group is the cokernel of $\delta_F$.
Thus the identification of $\Br(R)$ and $\Br(R_0)$ by signs induces an isomorphism $\Br_0(F)\simeq\Br_0(F_0)$ for the specialization in Theorem~\ref{thm:specialization}.
The quotient by this subgroup is determined by the Galois action on the geometric Picard group.

\begin{corollary}
\label{prop:brauer}
Let $F$ be a smooth projective geometrically rational surface over $R$.
There is a canonical isomorphism
\[
 \Br(F)/\Br_0(F)\simeq H^1(G,\Pic(F_C)).
\]
If, moreover, $F(R)\ne\varnothing$, the structural map identifies $\Br(R)$ with $\Br_0(F)$, and evaluation at any $R$-point splits this inclusion.
Putting $s\coloneqq b_0^{\mathrm{sa}}(F(R))$ in this case, we obtain, as abstract groups,
\[
 \Br(F)/\Br_0(F)\simeq(\mathbb Z/2)^{2s-2},\qquad
 \Br(F)\simeq(\mathbb Z/2)^{2s-1}.
\]
\end{corollary}

\begin{proof}
Since $F_C$ is a smooth projective rational surface over the algebraically closed field $C$, birational invariance gives $\Br(F_C)=\Br(\PP_C^2)=0$.
Continuing the Hochschild--Serre exact sequence in \eqref{eq:picard-descent} and using this vanishing, we obtain
\[
 \Br(R)\longrightarrow\Br(F)\longrightarrow H^1(G,\Pic(F_C))
 \longrightarrow H^3(G,C^\times).
\]
Here $H^3(G,C^\times)\simeq H^1(G,C^\times)=0$ by cyclic periodicity and Hilbert's Theorem~90.
This yields the canonical quotient isomorphism, without any assumption on $F(R)$.
If $x\in F(R)$, evaluation at $x$ splits the inclusion $\Br(R)\hookrightarrow\Br(F)$.
The group isomorphisms follow from $\Br(R)\simeq\mathbb Z/2$ and Theorem~\ref{thm:silhol}.
\end{proof}

The splitting given by evaluation can depend on the choice of the real point.
We summarize the resulting characterizations of rationality.

\begin{corollary}
\label{cor:brauer-rationality}
Let $F$ be a smooth projective geometrically rational surface over a real closed field $R$.
Assume that $F(R)\ne\varnothing$.
Then the following conditions are equivalent.
\begin{enumerate}[label=\textup{(\roman*)}]
\item $F$ is $R$-rational.
\item $F$ is stably $R$-rational.
\item $F(R)$ is semialgebraically connected.
\item $H^1(G,\Pic(F_C))=0$.
\item $\Br(F)/\Br_0(F)=0$.
\item The structural map $\Br(R)\to\Br(F)$ is an isomorphism.
\item $\Br(F)\simeq\mathbb Z/2$ as an abstract group.
\end{enumerate}
\end{corollary}

\begin{proof}
The equivalence of \textup{(i)}--\textup{(iv)} follows from Corollary~\ref{cor:stable}.
Corollary~\ref{prop:brauer} gives the equivalence of \textup{(iv)} and \textup{(v)}.

Since $F(R)\ne\varnothing$, the structural map $\Br(R)\to\Br(F)$ is injective.
Thus \textup{(v)} and \textup{(vi)} are equivalent.

Finally, putting $s\coloneqq b_0^{\mathrm{sa}}(F(R))$, Corollary~\ref{prop:brauer} gives
\[
 \Br(F)\simeq(\mathbb Z/2)^{2s-1}.
\]
Thus \textup{(vii)} holds precisely when $s=1$, which is equivalent to \textup{(iii)}.
\end{proof}

\begin{remark}
The assumption that $F(R)\ne\varnothing$ is essential in Corollary~\ref{cor:brauer-rationality}.
Take $F=Q\times_R\PP^1_R$ as in Example~\ref{ex:descent}.
Since $G$ acts trivially on $\Pic(F_C)\simeq\mathbb Z^2$, we have $H^1(G,\Pic(F_C))=0$, and hence $\Br(F)/\Br_0(F)=0$.
In fact, the obstruction $\delta_F$ in \eqref{eq:picard-descent} is surjective by the computation in that example.
Thus $\Br_0(F)=0$ and $\Br(F)=0$.
Nevertheless, $F$ has no $R$-point and cannot be $R$-rational.
\end{remark}

When the real locus is non-empty, Corollary~\ref{prop:brauer} determines the abstract Brauer group from the number of semialgebraically connected components of the real locus.
Describing the evaluation of individual Brauer classes on these components requires further information.


\begin{thebibliography}{99}

\bibitem{BCR98}
J.~Bochnak, M.~Coste, and M.-F.~Roy, \emph{Real Algebraic Geometry}, Ergebnisse der Mathematik und ihrer Grenzgebiete 36, Springer, 1998.

\bibitem{BW20}
O.~Benoist and O.~Wittenberg, \emph{On the integral Hodge conjecture for real varieties, I}, Invent. Math. \textbf{222} (2020), 1--77; \href{https://doi.org/10.1007/s00222-020-00965-8}{doi:10.1007/s00222-020-00965-8}.

\bibitem{CT19}
J.-L.~Colliot-Th\'el\`ene, \emph{Stably rational surfaces over a quasi-finite field}, Izv. Math. \textbf{83} (2019), no.~3, 521--533, \href{https://doi.org/10.1070/IM8761}{doi:10.1070/IM8761}; \href{https://arxiv.org/abs/1711.09595}{arXiv:1711.09595}.

\bibitem{CTKM08}
J.-L.~Colliot-Th\'el\`ene, N.~A.~Karpenko, and A.~S.~Merkurjev, \emph{Rational surfaces and canonical dimension of $\mathrm{PGL}_6$}, St. Petersburg Math. J. \textbf{19} (2008), 793--804; \href{https://arxiv.org/abs/math/0611777}{arXiv:math/0611777}.

\bibitem{CTPS26}
J.-L.~Colliot-Th\'el\`ene, A.~Pirutka, and F.~Scavia, \emph{Vari\'et\'es r\'eelles semi-alg\'ebriquement connexes non stablement rationnelles}, J. \'Ec. polytech. Math. \textbf{13} (2026), 1061--1098, \href{https://doi.org/10.5802/jep.343}{doi:10.5802/jep.343}; \href{https://arxiv.org/abs/2505.21477v2}{arXiv:2505.21477v2}.

\bibitem{CTS21}
J.-L.~Colliot-Th\'el\`ene and A.~N.~Skorobogatov, \emph{The Brauer--Grothendieck Group}, Ergebnisse der Mathematik und ihrer Grenzgebiete 71, Springer, 2021.

\bibitem{Com12}
A.~Comessatti, \emph{Fondamenti per la geometria sopra le superficie razionali dal punto di vista reale}, Math. Ann. \textbf{73} (1912), no.~1, 1--72. \href{https://doi.org/10.1007/BF01456659} {doi:10.1007/BF01456659}.

\bibitem{DK82}
H.~Delfs and M.~Knebusch, \emph{On the homology of algebraic varieties over real closed fields}, J. Reine Angew. Math. \textbf{335} (1982), 122--163.

\bibitem{DEJ14}
U.~Derenthal, A.-S.~Elsenhans, and J.~Jahnel, \emph{On the factor alpha in Peyre's constant}, Math. Comp. \textbf{83} (2014), 965--977; \href{https://arxiv.org/abs/1202.6287}{arXiv:1202.6287}.

\bibitem{Dol82}
I.~Dolgachev, \emph{Weighted projective varieties}, in Group Actions and Vector Fields, Lecture Notes in Mathematics 956, Springer, 1982, 34--71.

\bibitem{Dol12}
I.~Dolgachev, \emph{Classical Algebraic Geometry: A Modern View}, Cambridge University Press, 2012.

\bibitem{Ill78}
S.~Illman, \emph{Smooth equivariant triangulations of $G$-manifolds for $G$ a finite group}, Math. Ann. \textbf{233} (1978), 199--220. \href{https://doi.org/10.1007/BF01405351}{doi:10.1007/BF01405351}.

\bibitem{Isk80}
V.~A. Iskovskikh, \emph{Minimal models of rational surfaces over arbitrary fields}, Math. USSR-Izv. \textbf{14} (1980), no.~1, 17--39.

\bibitem{JL15}
J.~Jahnel and D.~Loughran, \emph{The Hasse principle for lines on del Pezzo surfaces}, Int. Math. Res. Not. IMRN \textbf{2015} (2015), no.~23, 12877--12919; \href{https://arxiv.org/abs/1410.5671}{arXiv:1410.5671}.

\bibitem{KMSU25}
E.~Kaya, S.~McKean, S.~Streeter, and H.~Uppal, \emph{Inverse curve problems on del Pezzo surfaces}, \href{https://arxiv.org/abs/2511.08688v1}{arXiv:2511.08688v1} (2025).

\bibitem{Kol97}
J.~Koll\'ar, \emph{Real algebraic surfaces}, arXiv:alg-geom/9712003 (1997).

\bibitem{KRSS18}
A.~Kulkarni, Y.~Ren, M.~Sayyary Namin, and B.~Sturmfels, \emph{Real space sextics and their tritangents}, Proceedings of ISSAC 2018, ACM, 2018, 247--254; \href{https://arxiv.org/abs/1712.06274}{arXiv:1712.06274}.

\bibitem{PR20}
A.~Parusi\'nski and G.~Rond, \emph{Algebraic varieties are homeomorphic to varieties defined over number fields}, Comment. Math. Helv. \textbf{95} (2020), 339--359, \href{https://doi.org/10.4171/CMH/490}{doi:10.4171/CMH/490}.

\bibitem{PSV11}
D.~Plaumann, B.~Sturmfels, and C.~Vinzant, \emph{Quartic curves and their bitangents}, J. Symbolic Comput. \textbf{46} (2011), 712--733.

\bibitem{Sch24}
C.~Scheiderer, \emph{A Course in Real Algebraic Geometry: Positivity and Sums of Squares}, Graduate Texts in Mathematics 303, Springer, 2024.

\bibitem{Sil87}
R.~Silhol, \emph{Cohomologie de Galois et cohomologie des vari\'et\'es alg\'ebriques r\'eelles; applications aux surfaces rationnelles}, Bull. Soc. Math. France \textbf{115} (1987), 107--125; \href{https://doi.org/10.24033/bsmf.2071}{doi:10.24033/bsmf.2071}.

\bibitem{Stacks}
The Stacks Project Authors, \emph{The Stacks Project}, \url{https://stacks.math.columbia.edu}.

\end{thebibliography}
\end{document}